\PassOptionsToPackage{table}{xcolor}
\documentclass[letterpaper, 10 pt, conference]{ieeeconf}  

\IEEEoverridecommandlockouts                              

\usepackage{graphicx}
\usepackage{epsfig}
\usepackage{times}
\usepackage{amsmath}
\usepackage{amssymb}

\usepackage{algorithm} 
\usepackage{algpseudocode} 
\usepackage{amsfonts}
\usepackage{bm}
\usepackage{cite}
\usepackage{commath}
\usepackage{fancyhdr}
\usepackage{float}
\usepackage[T1]{fontenc}
\usepackage[utf8]{inputenc}
\usepackage{xcolor}

\usepackage{soul} 
\usepackage{mathtools}
\usepackage{tabularx}
\usepackage{xcolor}
\let\labelindent\relax
\usepackage{enumitem}
\usepackage{hyperref}
\usepackage{soul} 

\usepackage{amsthm}
\usepackage{subcaption}
\usepackage{booktabs}
\usepackage{array}
\mathtoolsset{showonlyrefs}
\allowdisplaybreaks

\usepackage{auxiliary}
\usepackage{blindtext}

\newcommand{\DSub}{\textsf{DSub}}   
\newcommand{\SSub}{\textsf{SSub}}   
\newcommand{\DGrad}{\textsf{DGrad}} 
\newcommand{\SGrad}{\textsf{SGrad}} 

\renewcommand{\top}{\textit{\footnotesize \texttt{T}}} 

\theoremstyle{plain}
\newtheorem{theorem}{Theorem}
\newtheorem{lemma}[theorem]{Lemma}

\theoremstyle{definition}
\newtheorem{defn}{Definition}
\newtheorem{exmp}{Example}
\newtheorem{rem}{Remark}
\newtheorem{assumption}{Assumption}
\makeatletter
\let\NAT@parse\undefined
\makeatother
\usepackage{pifont}

\newcommand{\kM}{\kappa_{\mathcal M}}

\allowdisplaybreaks

\title{\huge \textbf{On the Finite-Time Analysis of \\ Intrinsic Decentralized Riemannian Optimization}}

\author{Duc Toan Nguyen, C\'esar A. Uribe
	\thanks{Department of Electrical and Computer Engineering, Rice University, Houston, TX, USA. \{duc.toan.nguyen,cauribe\}@rice.edu}
}

\begin{document}

	\maketitle

\begin{abstract}
We provide a finite-time analysis of the intrinsic decentralized (stochastic) (sub)gradient method for decentralized optimization on Riemannian manifolds. The analysis holds on geodesically convex domains of bounded diameter in manifolds with sectional curvature bounded above and below, a setting that includes positively curved spaces such as spheres, rotation groups, Grassmannians, and the Bures-Wasserstein manifold. We first prove that the exact Fréchet-mean consensus operator contracts the Fréchet variance linearly, with a factor that reduces to the Euclidean factor $\sigma_2(W)^2$ in the flat case. Building on this contraction, we establish $\mathcal O(1/t)$ network disagreement and exact $\mathcal O(T^{-1/2})$ guarantees for nonsmooth geodesically convex objectives and for smooth non-geodesically-convex objectives, with deterministic and stochastic oracles. In the flat limit, the bounds recover the rates and network dependence of Euclidean decentralized gradient descent, so curvature enters only through explicit geometric constants. Experiments on decentralized Riemannian medians on $SE(3)$ and decentralized PCA over the sphere support the theory.
\end{abstract}

\section{Introduction}
We consider the following optimization problem over a geodesically convex subset $\mathcal{X}$ of a $d$-dimensional Riemannian manifold $\mathcal{M}$:
\begin{equation}\label{prob:centralized-stochastic}
    \min_{x\in\mathcal{X}}  F(x)  \triangleq  \frac{1}{n}\sum_{i=1}^n f_i(x),
\end{equation}
where each local objective is $f_i(x) \triangleq \mathbb{E}_{\xi_i\sim D_i}[g_i(x,\xi_i)]$, or, in the empirical setting, $f_i(x) \triangleq \frac{1}{m_i}\sum_{j=1}^{m_i} g_i(x,\xi_i^j)$. Local objectives are either geodesically convex but possibly nonsmooth, or smooth but possibly non-geodesically convex. Our goal is to solve \eqref{prob:centralized-stochastic} in a decentralized manner over a network of $n$ agents, where agent $i$ has access only to its own objective $f_i$ and communicates with its neighbors. To this end, we introduce local copies $(x_1,\dots,x_n)\in\mathcal{X}^n$ and look for solutions of the lifted problem of minimizing $f(\mathbf{x}) \triangleq ({1}/{n})\sum_{i=1}^n f_i(x_i)$ subject to $x_1=x_2=\cdots = x_n$. If $x_\ast$ solves \eqref{prob:centralized-stochastic}, then $\mathbf{x}_\ast \triangleq (x_\ast,\dots,x_\ast)$ solves the lifted problem.

Problem~\eqref{prob:centralized-stochastic} arises whenever a manifold-valued model, or a manifold constraint, is coupled with distributed data (see Table~\ref{tab:applications}). For example, in \emph{pure consensus}, agents must agree on a manifold-valued quantity, as in attitude synchronization of rigid bodies, rotation averaging in camera networks, and agreement on subspaces or covariance matrices \cite{sarlette2009consensus,tron2012riemannian,hartley2013rotation}. Another example is \emph{nonsmooth geodesically convex} problems, e.g., the Riemannian (geometric) median $f_i(x)=\frac{1}{m_i}\sum_{j}d(x,a_{ij})$ with application to robust location estimators for directions, rotations, and covariance matrices \cite{fletcher2009geometric,yang2010riemannian}. The median is geodesically convex on the domains we consider, yet it is not differentiable at the data points, and its Euclidean analog is the aggregation rule of choice in robust and Byzantine-resilient federated learning~\cite{pillutla2022robust}. Decentralized manifold-valued versions arise, for instance, when covariance descriptors of EEG recordings are pooled across sites \cite{barachant2012multiclass} or when rotation estimates from several sensors, some of them faulty, are fused. Smooth geodesically convex problems, such as the Fr\'echet (Karcher) mean \cite{afsari2011riemannian}, are covered as a special case. A third example consists of \emph{smooth non-geodesically-convex} problems, which include principal component analysis on the sphere and on the Grassmannian \cite{edelman1998geometry,wang2024icassp,wang2025riemannian}, low-rank matrix completion \cite{boumal2011rtrmc}, Gaussian mixture estimation \cite{hosseini2015matrix}, Bures-Wasserstein barycenters of Gaussian distributions, whose objective is not geodesically convex because of the positive curvature of the Bures-Wasserstein manifold \cite{agueh2011barycenters,chewi2020gradient,altschuler2021averaging}, and Fr\'echet regression on non-Euclidean responses \cite{petersen2019frechet,xu2025wasserstein,zhou2026proximal,kimura2025theoretical,nguyen2026frechet}, whose prediction step is a weighted Fr\'echet mean with weights of arbitrary sign and is therefore non-geodesically-convex in general. 

\begin{table}[t]
\centering
\scriptsize
\setlength{\tabcolsep}{2pt}
\renewcommand{\arraystretch}{1.15}
\begin{tabularx}{\columnwidth}{@{}>{\raggedright\arraybackslash}p{2.75cm} >{\raggedright\arraybackslash}p{1.70cm} >{\raggedright\arraybackslash}X >{\raggedright\arraybackslash}p{1.05cm}@{}}
\toprule
\textbf{Application} & \textbf{Manifold ($K$)} & \textbf{Local cost $f_i$} & \textbf{Regime}\\
\midrule
Attitude synchronization, rotation averaging \cite{sarlette2009consensus,tron2012riemannian,hartley2013rotation} & $SO(3)$, $K\in[0,\tfrac14]$ & none (agreement only) & Consensus\\
\hline
Subspace / covariance agreement \cite{sarlette2009consensus,tron2012riemannian} & $\mathrm{Gr}(p,d)$, $K\in[0,2]$; SPD, $K\le 0$ & none (agreement only) & Consensus\\
\midrule
Riemannian median, robust aggregation \cite{fletcher2009geometric,yang2010riemannian,pillutla2022robust} & $\mathbb S^{d-1}$, $SO(3)$, SPD, $\mathbb H^d$ & $\frac{1}{m_i}\sum_j d(x,a_{ij})$ & NS g-cvx\\
\hline
Fr\'echet (Karcher) mean \cite{afsari2011riemannian} & any of the above & $\frac{1}{2m_i}\sum_j d^2(x,a_{ij})$ & S g-cvx\\
\midrule
PCA / Rayleigh quotient \cite{edelman1998geometry,wang2024icassp} & $\mathbb S^{d-1}$, $K=1$ & $-\frac12 x^\top C_i x$ & S non-g-cvx\\
\hline
$k$-PCA, matrix completion \cite{boumal2011rtrmc,bendokat2024grassmann} & $\mathrm{Gr}(p,d)$, $K\in[0,2]$ & $-\frac12\mathrm{tr}(U^\top C_i U)$, completion loss & S non-g-cvx\\
\hline
Gaussian (BW) barycenter \cite{agueh2011barycenters,chewi2020gradient,altschuler2021averaging} & BW, $K\ge 0$\,$^{(a)}$ & $\frac{1}{2m_i}\sum_j W_2^2(\Sigma,\Sigma_{ij})$ & S non-g-cvx\\
\hline
Fr\'echet regression (signed weights) \cite{petersen2019frechet,nguyen2026frechet} & BW, $\mathbb S^{d-1}$, SPD & $\frac{1}{2m_i}\sum_j s_{ij}d^2(x,a_{ij})$, $s_{ij}\in\mathbb R$ & S non-g-cvx\\
\hline
Gaussian mixture estimation \cite{hosseini2015matrix} & SPD, $K\le 0$ & negative log-likelihood & S non-g-cvx\\
\bottomrule
\end{tabularx}
\caption{\footnotesize Representative decentralized problems covered by our results, grouped by regime: consensus only (Section~\ref{sec:consensus}), nonsmooth (NS) or smooth (S) geodesically convex objectives (Section~\ref{sec:convex}), and smooth non-geodesically-convex objectives (Section~\ref{sec:nonconvex}). Curvature ranges refer to the standard metrics (bi-invariant on $SO(3)$, canonical on $\mathrm{Gr}(p,d)$, affine-invariant on SPD). In every case, Assumption~\ref{assum:manifold} is imposed on a bounded geodesically convex domain $\mathcal X$. $^{(a)}$On the Bures-Wasserstein (BW) manifold, the curvature is nonnegative \cite{takatsu2011wasserstein} and bounded on sets of covariance matrices whose eigenvalues are bounded away from zero \cite{massart2019curvature}.}
\label{tab:applications}
\vspace{-0.2cm}
\end{table}
 
Existing (decentralized) Riemannian methods fall into two families. \emph{Extrinsic} methods represent $\mathcal M$ as a submanifold of some $\mathbb R^N$, average iterates or gradients in $\mathbb R^N$, and return to $\mathcal M$ through projections, retractions, and vector transports~\cite{chen2021decentralized,deng2025decentralized,zhao2026distributed}. Their analyses therefore rest on properties of the \emph{embedding}, such as proximal smoothness of $\mathcal M$ in $\mathbb R^N$ and second-order regularity bounds on the retraction \cite{absil2008optimization}, rather than on the intrinsic geometry of $\mathcal M$. As a result, the constants are not geometric invariants, and the role of curvature is absorbed into embedding-dependent quantities. Moreover, manifolds defined as quotients (Grassmannians, the Bures-Wasserstein manifold) or non-compact Hadamard manifolds (the SPD manifold, hyperbolic space) fall outside frameworks built on compact embedded submanifolds. \emph{Intrinsic} methods, in contrast, use only the Riemannian distance, the exponential and logarithmic maps, parallel transport, and Fr\'echet means. They are invariant under isometries, apply to any manifold on which these primitives are available, and make the dependence on curvature explicit. \textit{This paper adopts the intrinsic viewpoint throughout.}

\subsection{Why Intrinsic Decentralized Gradient Descent Beyond Hadamard Manifolds Is Not a Routine Extension}\label{subsec:challenges}

We analyze a direct analog of the seminal Euclidean decentralized (sub)gradient descent \cite{nedic2009distributed,sundhar2010distributed,chen2012diffusion}, in which averages are weighted Fr\'echet means, and (sub) gradient steps become exponential-map steps. Its analysis, however, cannot be transcribed in such a trivial way.  Even when curvature is allowed, existing approaches restricted to Hadamard manifolds (complete simply connected manifolds of nonpositive curvature), e.g., the affine-invariant SPD manifold and hyperbolic space, fail when positive curvature is allowed. This is important as Table~\ref{tab:applications} shows that many common applications use geometries that are \emph{positively} curved, e.g., the sphere ($K\equiv 1$), the rotation group $SO(3)$, the Grassmannian, and the Bures-Wasserstein manifold. In particular, Euclidean proofs rely on three facts that fail on a curved manifold, and on positively curved manifolds in particular.
 
\emph{(C1) There is no linear structure in which to aggregate, and no averaged dynamics to track.} Euclidean analyses of decentralized gradient descent \cite{nedic2009distributed,yuan2016convergence,zeng2018nonconvex,lian2017can} are built on the virtual centralized sequence $\bar x^{t+1}=\bar x^t-\frac{\eta_t}{n}\sum_i\nabla f_i(x_i^t)$, which is exact because a doubly stochastic matrix preserves the arithmetic mean. On a manifold, the local gradients $\mathrm{grad} f_i(x_i^t)$ live in different tangent spaces $T_{x_i^t}\mathcal M$ and cannot be summed, and the Fr\'echet mean of the network is in general not preserved by the consensus step. Consequently, no recursion for $\bar x^t$ is available, and the descent argument must be analyzed differently.
 
\emph{(C2) Positive curvature breaks the comparison inequalities used on Hadamard manifolds.} On a Hadamard manifold, the squared distance is $1$-strongly geodesically convex and every weighted Fr\'echet mean satisfies Sturm's variance inequality \cite{sturm2003probability}, which plays the role that Jensen's inequality plays in Euclidean averaging arguments and on which existing linear-contraction analyses of Fr\'echet-mean consensus rely \cite{chensun2024doro}. When $K_{\max}>0$, geodesics between two points may fail to be unique, Fr\'echet means may fail to be unique or may leave the convex hull of the data, and the variance inequality holds only with a curvature-dependent deficiency that vanishes as the diameter approaches $\pi/(2\sqrt{K_{\max}})$. Every step that uses convexity of $d^2(\cdot,z)$ must therefore be replaced by a quantitative positive-curvature substitute.
 
\emph{(C3) Linearization distorts the spectral argument.} In Euclidean space, network disagreement is controlled by $\sum_{i,j}w_{ij}\|y_i-y_j\|^2={2\,\mathbf y^\top(I-W)\mathbf y}$ applied to the stacked vector $\mathbf y$. On a manifold there is no stacked vector; any tangent-space representation of the network distorts pairwise distances by curvature-dependent factors, and these distortions must be controlled in both directions.
 
Our analysis addresses (C1)-(C3) through one structural property of the exact consensus step: because each agent solves its local Fr\'echet-mean problem exactly, the weighted logarithms of its neighbors' points sum to zero in the tangent space of its new iterate (identity~\eqref{eq:wfm-foc} below). This identity is the Riemannian replacement for the statement that $x_i^{t+1}$ is a weighted average of the points $y_j^{t+1}$, and it removes precisely the first-order cross terms that the lack of linearity would otherwise leave behind, in the consensus, geodesically convex, and non-geodesically-convex analyses alike. No such cancellation is available for a one-step Log-Exp consensus update, for which the cross terms do not vanish (Remark~\ref{rem:why-wfm}).

\begin{table*}[t]
\centering
\scriptsize
\setlength{\tabcolsep}{2.2pt}
\renewcommand{\arraystretch}{1.18}
\begin{tabularx}{\textwidth}{
@{}
>{\centering\arraybackslash}m{2.0cm}
>{\centering\arraybackslash}m{1.1cm}
>{\centering\arraybackslash}m{0.5cm}
>{\centering\arraybackslash}m{2.2cm}
>{\centering\arraybackslash}m{1.35cm}
>{\centering\arraybackslash}m{2.6cm}
>{\centering\arraybackslash}m{2.4cm}
>{\centering\arraybackslash}m{2.4cm}
>{\centering\arraybackslash}X
@{}}
\toprule
\textbf{Method} & \textbf{Setting} & \textbf{Oracle} & \textbf{Geometry} & \textbf{Consensus step} & \textbf{Consensus guarantee} & \textbf{Nonsmooth g-convex} & \textbf{Smooth g-convex} & \textbf{Smooth non-g-convex}\\
\midrule
Tron et al.~\cite{tron2012riemannian} & Consensus & -- & Bounded curvature, $K_{\max}>0$ & One-step & Asymptotic & -- & -- & --\\
\hline
Kraisler et al.~\cite{kraisler2023distributed} & Consensus & -- & Curvature bounded above & Exact RCM & Asymptotic & -- & -- & --\\
\hline
\rowcolor{gray!15}
\textbf{This work} & \textbf{Consensus} & -- & \textbf{Bounded curvature, $K_{\max}>0$} & \textbf{Exact WFM} & \textbf{Linear$^{(\dagger)}$} & -- & -- & --\\
\midrule
Chen \& Sun~\cite{chensun2024doro} & Online & D & Hadamard & Exact WFM & Linear (Hadamard); inexact $\mathcal O(\eta)$ & -- & $\mathcal O(\sqrt{T(1{+}P_T)})$\textcolor{red}{$^{(\ast)}$} & --\\
\hline
Sahinoglu \& Shahrampour~\cite{sahinoglu2025decentralized} & Online & D/B & Bounded curvature, $K_{\max}>0$ & One-step & Linear$^{(\ddagger)}$; inexact $\mathcal O(\eta)$ & -- & $\mathcal O(\sqrt{T})$\textcolor{red}{$^{(\ast)}$} & --\\
\hline
Cai et al.~\cite{cai2026decentralized} & Online & D/B & Bounded curvature, $K_{\max}>0$ & One-step & $\mathcal O(\log T)$ (cumulative error) & -- & $\mathcal O(\log T)$ (strongly g-convex) & --\\
\hline
Cai et al.~\cite{cai2026curvature} & Online & D & Hadamard & Exact WFM & Linear (Hadamard); $\mathcal O(\sum_t\eta_t)$ (cumulative error) & $\mathcal O(\sqrt{T})$\textcolor{red}{$^{(\ast)}$}/$\mathcal O(\log T)$ (h-convex / strongly h-convex) & $\mathcal O(\sqrt{T})$\textcolor{red}{$^{(\ast)}$}/$\mathcal O(\log T)$ (h-convex / strongly h-convex) & --\\
\hline
Hu et al.~\cite{hu2026nearly} & Online & P & Hadamard & Exact WFM & Linear (Hadamard) & -- & $\mathcal O(\sqrt{T})$ / $\mathcal O(\log T)$ (g-convex / strongly g-convex) & --\\
\midrule
Shah~\cite{shah2017distributed} & Static & D/S & Bounded curvature, $K_{\max}>0$ & One-step + GT & Asymptotic & -- & Asymptotic & Asymptotic\\
\hline
Asgharivaskasi et al.~\cite{asgharivaskasi2025riemannian} & Static & D & Compact manifold & One-step & Asymptotic & -- & Asymptotic & Asymptotic\\
\hline
Wang et al.~\cite{wang2025riemannian} & Static & S & Bounded curvature, $K_{\max}>0$ & One-step & Inexact $\mathcal O(\mu^2)$ & -- & Inexact & --\\
\hline
Wang et al.~\cite{wang2025distributed} & Static & S & Bounded curvature, $K_{\max}>0$ & One-step & Inexact $\mathcal O(\mu^2)$ & -- & -- & Inexact\\
\hline
Nguyen \& Uribe~\cite{nguyen2026intrinsic} & Static & S & Bounded curvature, $K_{\max}>0$ & One-step & Exact $\mathcal O(1/T)$ & -- & Exact $\widetilde{\mathcal O}(T^{-1/2})$ & --\\
\midrule
\rowcolor{gray!15}
\textbf{This work} & \textbf{Static} & \textbf{D/S} & \textbf{Bounded curvature, $K_{\max}>0$} & \textbf{Exact WFM} & \textbf{Exact $\mathcal O(1/T)$} & \textbf{Exact $\mathcal O(T^{-1/2})$} & \textbf{Exact $\mathcal O(T^{-1/2})$} & \textbf{Exact $\mathcal O(T^{-1/2})$}\\
\bottomrule
\end{tabularx}
\caption{\footnotesize Comparison of intrinsic decentralized Riemannian methods. \textbf{Setting}: consensus only, online (time-varying objectives), or static (fixed objective). For online methods, rates are regret bounds; an $\mathcal O(\sqrt T)$ regret corresponds to an $\mathcal O(T^{-1/2})$ average error. \textbf{Oracle}: deterministic (D) or stochastic (S) (sub)gradients, bandit feedback (B), or proximal steps on the local losses (P). \textbf{Consensus step}: a single Log-Exp step toward the neighbors (one-step, possibly with gradient tracking, GT), an exact weighted Fr\'echet mean (WFM), or a Riemannian center of mass (RCM). For Cai et al.~\cite{cai2026decentralized,cai2026curvature}, the consensus bounds refer to cumulative network error rather than a per-iterate rate. Horospherically convex (h-convex) functions form a subclass of g-convex functions on Hadamard manifolds \cite{cai2026curvature}. \textbf{Nonsmooth / smooth g-convex}: guarantees for nonsmooth or differentiable geodesically convex objectives, respectively; a guarantee for nonsmooth objectives also covers differentiable ones with bounded gradients and is repeated in the smooth column. ``Exact'': vanishing consensus, optimality, or stationarity error, as opposed to convergence to a neighborhood set by constant step sizes $\eta$, $\alpha$, $\mu$. \textcolor{red}{$^{(\ast)}$}Constant step size tuned to a prespecified horizon $T$ (and, for \cite{chensun2024doro}, to the path length $P_T$). $^{(\ddagger)}$Factor depends on the consensus step size; iterates are assumed to remain in the domain. $^{(\dagger)}$Factor depends only on $(K_{\min},K_{\max},D,\sigma_2(W))$, requires no invariance assumption, and reduces to $\sigma_2(W)^2$ when $K\equiv 0$ (Theorem~\ref{prop:true-consensus-var_x_var_y_alg_1-no-assump}, Remarks~\ref{rem:why-wfm}-\ref{rem:flat-limit}).}
\label{tab:intrinsic_comparison}
\vspace{-0.2cm}
\end{table*}

\subsection{Related Work and Gap}

Intrinsic decentralized methods include Riemannian consensus \cite{tron2012riemannian,kraisler2023distributed}, distributed optimization with gradient tracking \cite{shah2017distributed}, online optimization \cite{chensun2024doro,sahinoglu2025decentralized,cai2026decentralized,cai2026curvature}, multi-robot optimization \cite{asgharivaskasi2025riemannian}, and diffusion-type deterministic and stochastic methods \cite{wang2025riemannian,wang2025distributed,nguyen2026intrinsic}. Table~\ref{tab:intrinsic_comparison} compares them along three axes: the consensus operator, the type of consensus guarantee, and the optimality guarantee in each objective class. Three gaps emerge. \emph{First}, a linear contraction of exact Fr\'echet-mean consensus is known only on Hadamard manifolds \cite{chensun2024doro}, where it has recently been combined with horospherically convex objectives to obtain curvature-independent online regret bounds \cite{cai2026curvature}; beyond Hadamard manifolds, linear contraction has been established for a one-step Log-Exp update \cite[Thm.~III.2]{sahinoglu2025decentralized}, whose factor depends on a consensus step size and whose analysis assumes that the iterates remain in the domain at every iteration. \emph{Second}, exact non-asymptotic optimality guarantees for static geodesically convex problems are available only for smooth objectives \cite{nguyen2026intrinsic}, which excludes the Riemannian median and other nonsmooth estimators, and they carry an additional logarithmic factor, $\widetilde{\mathcal O}(T^{-1/2})$. The online methods \cite{chensun2024doro,sahinoglu2025decentralized,cai2026curvature} attain $\mathcal O(\sqrt T)$-type regret bounds, but only with a constant step size tuned to a prespecified horizon $T$. Concurrently, \cite{hu2026nearly} obtained curvature-free $\mathcal O(\sqrt T)$ regret on Hadamard manifolds with a horizon-independent step size. \emph{Third}, and most importantly, no exact finite-time guarantee exists for smooth non-geodesically-convex objectives: existing intrinsic results are either asymptotic \cite{shah2017distributed,asgharivaskasi2025riemannian} or converge only to a neighborhood whose size is set by constant step sizes \cite{wang2025distributed}.
 
\subsection{Contributions}
We analyze a single intrinsic algorithm, the exact-Fr\'echet-mean analog of decentralized (stochastic) (sub)gradient descent, under four local oracles, on geodesically convex domains of manifolds with sectional curvature in $[K_{\min},K_{\max}]$, $K_{\max}>0$ allowed. Our contributions are organized according to the three regimes above, followed by a discussion of the analysis's implications for the role of curvature.
 
\begin{enumerate}[leftmargin=1.3em,itemsep=2pt,topsep=2pt]
\item \emph{Consensus (Section~\ref{sec:consensus}).} We prove that the exact weighted Fr\'echet-mean consensus operator contracts the Fr\'echet variance by an explicit curvature-dependent factor (Theorem~\ref{prop:true-consensus-var_x_var_y_alg_1-no-assump}). To our knowledge, this is the first linear contraction of exact Fr\'echet-mean consensus beyond Hadamard manifolds. The result differs from the one-step contraction of \cite{sahinoglu2025decentralized} in four respects: the operator maps $\mathcal X^n$ into itself without an invariance assumption; there is no consensus step size to tune; the factor is explicit in the curvature bounds, the diameter, and the spectral gap; and it reduces exactly to the optimal Euclidean factor $\sigma_2(W)^2$ in the flat case. The exact step requires no more communication than a one-step update, only additional local computation. Moreover, an explicit example on the sphere shows that the Hadamard factor $\sigma_2(W)^2$ of \cite{chensun2024doro} fails under positive curvature, and that the exact step can contract strictly faster than every one-step update with consensus step size in $(0,1]$ (Example~\ref{ex:exact-one-step}). Combined with diminishing (sub)gradient steps, the contraction gives $\mathcal O(1/t)$ network disagreement for all four oracles (Theorems~\ref{thm:deterministic-consensus}-\ref{thm:stochastic-consensus}).
\item \emph{Nonsmooth geodesically convex objectives (Section~\ref{sec:convex}).} Using only Riemannian subgradients, we establish exact {$\mathcal O(T^{-1/2})$} optimality-gap bounds with deterministic and stochastic oracles (Theorems~\ref{thm:convex-deterministic}-\ref{thm:convex-stochastic}). To our knowledge, these are the first guarantees for intrinsic decentralized geodesically convex optimization that attain this rate with a horizon-independent step size and without a logarithmic factor. They improve the $\widetilde{\mathcal O}(T^{-1/2})$ rate of \cite{nguyen2026intrinsic}, which also requires smooth objectives, and the order $T^{-1/2}$ cannot be improved even by centralized first-order methods on nonsmooth Lipschitz convex problems \cite{nesterov2018lectures}. The results extend the classical Euclidean decentralized subgradient method \cite{nedic2009distributed,sundhar2010distributed} and the centralized Riemannian subgradient method \cite{ferreira1998subgradient,bento2017iteration} to the intrinsic decentralized setting with $K_{\max}>0$. The results apply directly to decentralized Riemannian medians.
\item \emph{Smooth non-geodesically-convex objectives (Section~\ref{sec:nonconvex}).} We prove $\min_{t\le T}\|\mathrm{grad}F(\bar x^t)\|^2={\mathcal O(T^{-1/2})}$, deterministically and in expectation, with a network-dependent term that scales only as the inverse spectral gap (Theorems~\ref{thm:nonconvex-deterministic}-\ref{thm:nonconvex-stochastic}). To our knowledge, these are the first exact finite-time stationarity guarantees for intrinsic decentralized Riemannian optimization. The proof replaces the averaged dynamics of Euclidean analyses, which do not exist on a manifold, by a network potential that never increases across the exact consensus step; it covers decentralized PCA, Bures-Wasserstein barycenters, and Fr\'echet regression with signed weights.
\item \emph{Euclidean consistency and the price of curvature (Section~\ref{sec:scaling}).} In the flat limit, all geometric constants take their Euclidean values, the algorithm reduces to the adapt-then-combine form of decentralized gradient descent, and our deterministic and stochastic bounds recover the rate and the network dependence of Euclidean decentralized gradient descent, including the $\mathcal O(n^2)$ worst-case scaling on cycles. Curvature and diameter enter only through explicit geometric constants, chiefly a distortion factor that rescales the effective spectral gap. In this sense, our results quantify exactly what changes when decentralized gradient descent is moved from $\mathbb R^d$ to a curved manifold, and what does not.
\end{enumerate}
 
In \cite{nguyen2026intrinsic}, we analyzed a one-step diffusion method for smooth geodesically convex objectives with stochastic gradients and obtained the rate $\widetilde{\mathcal O}(T^{-1/2})$. The present paper strengthens that result in three ways: the consensus operator is exact, and its linear contraction (Theorem~\ref{prop:true-consensus-var_x_var_y_alg_1-no-assump}) is new; the geodesically convex rate is improved to $\mathcal O(T^{-1/2})$ and now covers nonsmooth objectives and deterministic oracles; and the non-geodesically-convex analysis of Section~\ref{sec:nonconvex} and the network-scaling discussion of Section~\ref{sec:scaling} have no counterpart in \cite{nguyen2026intrinsic}. All proofs are given in the Appendix.

\section{Intrinsic Decentralized Riemannian (Stochastic) (Sub)gradient Descent}\label{sec:Algorithm}
We analyze a single intrinsic decentralized method, Algorithm~\ref{alg:unified}, that covers all settings in this paper by choosing a local oracle. At iteration $t$, each agent first takes a local Riemannian (sub)gradient step from $x_i^t$ along a geodesic, and then replaces its iterate by the weighted Fr\'echet mean (WFM) of its neighbors' intermediate iterates. The method is the intrinsic counterpart of the classical decentralized subgradient and stochastic subgradient methods \cite{nedic2009distributed,sundhar2010distributed}, written in adapt-then-combine form \cite{chen2012diffusion}: Euclidean (sub)gradient steps become exponential-map steps and Euclidean averaging becomes a WFM, so no ambient Euclidean representation is needed. With a single agent, the consensus step returns $y_1^{t+1}$ itself, and the subgradient variant reduces to the Riemannian subgradient method \cite{ferreira1998subgradient,bento2017iteration}.
 
\begin{algorithm}[h!]
\caption{Intrinsic Decentralized Riemannian (Stochastic) (Sub)gradient Descent}\label{alg:unified}
\begin{algorithmic}[1]
\State \textbf{Initialization}: Number of epochs $T$, (sub)gradient step sizes $\{\eta_t\}_{t=1}^T$, communication matrix $W=[w_{ij}]$, local oracle $\in\{\DSub,\SSub,\DGrad,\SGrad\}$. Initial points $x^1_i = x^1 \in \mathcal{X}, \forall i$. 
\For{$t = 1,2,\cdots, T$}
    \State Local direction $v_i^t\in T_{x_i^t}\mathcal M$:
    \Statex \hspace{\algorithmicindent}\hspace{\algorithmicindent}$v_i^t=\begin{cases}
        s_i(x_i^t)\in\partial f_i(x_i^t), & \text{\DSub}\\
        \hat s_i^t, & \text{\SSub}\\
        \mathrm{grad} f_i(x_i^t), & \text{\DGrad}\\
        \widehat{\mathrm{grad}} f_i(x_i^t), & \text{\SGrad}
    \end{cases}$
    \State $y_i^{t+1} =\exp_{x_i^t} \left(-\eta_t\,v_i^t\right)$
    \State $x_i^{t+1} = \underset{x\in\mathcal X}{\arg\min}
    \sum_{j=1}^n w_{ij}d^2(x,y_j^{t+1})$
\EndFor
\end{algorithmic}
\end{algorithm}
 
The four local oracles differ only in the direction $v_i^t$: a Riemannian subgradient (\DSub) or a stochastic subgradient whose conditional expectation is a subgradient (\SSub), for possibly nonsmooth geodesically convex objectives; and the Riemannian gradient (\DGrad) or an unbiased stochastic gradient (\SGrad), for smooth, possibly non-geodesically-convex objectives. When $f_i$ is differentiable and geodesically convex, $\mathrm{grad} f_i(x_i^t)\in\partial f_i(x_i^t)$ (Remark~\ref{rem:subgradient}), so \DGrad{} and \SGrad{} are special cases of \DSub{} and \SSub{} in that regime. Each agent computes its consensus step locally, by Riemannian gradient descent on $\phi_i^t(x)=\frac{1}{2}\sum_{j=1}^n w_{ij}d^2(x,y_j^{t+1})$, whose Riemannian gradient is $-\sum_{j=1}^n w_{ij}\log_x(y_j^{t+1})$: starting from $z_i^0\in\mathcal X$, it iterates $z_i^{k+1}=\exp_{z_i^k}\big(\gamma_k\sum_{j=1}^n w_{ij}\log_{z_i^k}(y_j^{t+1})\big)$ \cite{afsari2013convergence}. Since the points $\{y_j^{t+1}\}$ stay fixed during these inner iterations, each outer iteration needs only one round of communication.
 
In the next section, we will introduce the geometric preliminaries for the analysis of Algorithm~\ref{alg:unified}.

\section{Geometric Preliminaries} \label{sec:prelim}
This section introduces the geometric quantities and regularity conditions used throughout the analysis and collects the geometric estimates on which the proofs rely.
 
\begin{defn}[Geodesically convex function]\label{defn:g-convex} A function $f: \mathcal{X} \to \mathbb{R}$ is geodesically convex (g-convex) on $\mathcal{X}$ if, for every geodesic segment $\gamma:[0,1]\to\mathcal{X}$, the composition $f\circ\gamma:[0,1]\to\mathbb{R}$ is convex, i.e., $f(\gamma(\lambda))\leq(1-\lambda)f(\gamma(0))+\lambda f(\gamma(1))$ for all $\lambda\in[0,1]$.
\end{defn}
 
\begin{defn}[Riemannian subgradient]\label{defn:subgradient} A vector $s\in T_x\mathcal{M}$ is a (Riemannian) subgradient of $f:\mathcal{X}\to\mathbb{R}$ at $x\in\mathcal{X}$ if $f(y)\geq f(x)+\langle s,\log_x(y)\rangle$ for all $y\in\mathcal{X}$. The set of all subgradients of $f$ at $x$, denoted by $\partial f(x)$, is called the (Riemannian) subdifferential of $f$ at $x$.
\end{defn}
 
\begin{rem}\label{rem:subgradient}
Definitions~\ref{defn:g-convex} and~\ref{defn:subgradient} follow \cite{bento2017iteration}, where the subgradient inequality is written as $f(\exp_x v)\geq f(x)+\langle s,v\rangle$; under Assumption~\ref{assum:manifold} below, $\log_x$ inverts $\exp_x$ on $\mathcal{X}$, so the two forms coincide with $v=\log_x(y)$. If $f$ is g-convex and differentiable at $x\in\mathcal X$, then $\mathrm{grad} f(x)\in\partial f(x)$, i.e., $f(y) \geq f(x) + \langle \mathrm{grad} f(x), \log_x(y)\rangle$ for all $y\in\mathcal{X}$; if, moreover, $x$ is an interior point of $\mathcal{X}$, then $\partial f(x)=\{\mathrm{grad} f(x)\}$.
\end{rem}
 
\begin{defn}[$L$-smooth function]\label{defn:smooth} A continuously differentiable function $f: \mathcal{X} \to \mathbb{R}$ is $L$-smooth if, for every $x,z\in\mathcal{X}$, $\left\| \grad f(z) - \Gamma_{x}^{z}\grad f(x) \right\| \leq Ld(x,z),$ where $\Gamma_x^z:T_x\mathcal{M}\rightarrow T_z\mathcal{M}$ denotes parallel transport along the unique minimizing geodesic from $x$ to $z$. On the geodesically convex set $\mathcal X$, this implies the quadratic upper bound $f(y) \leq f(x) + \langle \mathrm{grad} f(x), \log_x(y)\rangle + \frac{L}{2}d^2(x,y)$ for all $x,y \in \mathcal{X}$ \cite{boumal2023introduction}.
\end{defn}
 
\begin{defn}[Fréchet mean]
Given \(\{x_i\}_{i=1}^n \subset \mathcal{X}\), define $
\bar{x} \in \arg\min_{x \in \mathcal{X}} \varphi(x)$ and
$\varphi(x) \triangleq ({1}/{n})\sum_{i=1}^n d^2(x_i,x)$. If the minimizer exists, the Fréchet variance is defined by $\mathrm{Var}(\{x_i\}_{i=1}^n) \triangleq  \varphi(\bar{x})$. If the Fr\'echet mean is not unique, we fix an arbitrary measurable selection and denote it by \(\bar{x}\).
\end{defn}
 
\begin{assumption}[Network topology]\label{assum:Network-topology}
The network is connected, and the communication matrix $W=[w_{ij}] \in \mathbb{R}^{n\times n}$ is symmetric, doubly stochastic, entrywise nonnegative, and has positive diagonal entries. Moreover, $w_{ij}=0$ if agents $i$ and $j$ are not connected, and $w_{ij} > 0$ if they are connected. Denote by $\sigma_2(W)$ the second largest singular value of $W$. Under these conditions, $\sigma_2(W)\in[0,1)$.
\end{assumption}
 
\begin{assumption}[Manifold]\label{assum:manifold}
The following conditions hold:
\begin{itemize}[leftmargin=2.0em,left=-1pt,itemsep=1pt, parsep=-1pt, topsep=-0pt, partopsep=-1pt]
\item The set $\mathcal{X}\subset \mathcal{M}$ is compact and geodesically convex.
    \item The sectional curvature $K$ inside $\mathcal{X}$ is bounded from below and above, $K_{\min}~\leq~K ~\leq~K_{\max}$.
    \item The diameter $D$ of set $\mathcal{X}$ is bounded by $0<D< \mathrm{inj}(\mathcal{X})$. If $K_{\max} > 0$, we further assume that $D < {\pi}/{(2\sqrt{K_{\max}})}$, where the injectivity radius $\mathrm{inj}(\mathcal{X}) \triangleq \inf_{x\in\mathcal{X}} \mathrm{inj}_{\mathcal M}(x)$ ensures the unique existence of the logarithmic map $\log_x(y)$ for any $x, y \in \mathcal{X}$.
\end{itemize}
\end{assumption}

\begin{defn}[Geometric constants {\cite{sahinoglu2025decentralized}}]\label{defn:geom-constants}
For $\kappa\in\mathbb R$ and ${r>0}$, define
\begin{align*}
g_1(\kappa,r)&\triangleq\begin{cases}\dfrac{\sqrt{-\kappa}\,r}{\tanh(\sqrt{-\kappa}\,r)}, & \kappa<0,\\[1ex] 1, & \kappa\ge0,\end{cases}\\
g_2(\kappa,r)&\triangleq\begin{cases}1, & \kappa\le0,\\ \sqrt{\kappa}\,r\cot(\sqrt{\kappa}\,r), & \kappa>0,\end{cases}\\
g_3(\kappa,r)&\triangleq\begin{cases}\dfrac{1}{-\kappa r^2}\Big(\dfrac{\sinh(\sqrt{-\kappa}\,r)}{\sqrt{-\kappa}\,r}-1\Big), & \kappa<0,\\[1ex] \tfrac16, & \kappa\ge0,\end{cases}\\
g_4(\kappa,r)&\triangleq\begin{cases}\tfrac16, & \kappa\le0,\\[1ex] \dfrac{1}{\kappa r^2}\Big(\dfrac{\sqrt{\kappa}\,r}{\sin(\sqrt{\kappa}\,r)}-1\Big), & \kappa>0.\end{cases}
\end{align*}
With $\bar\kappa\triangleq\max\{|K_{\min}|,|K_{\max}|\}$, we define
\begin{align*}
&C_1\triangleq g_1(K_{\min},D),\qquad C_2\triangleq g_2(K_{\max},D),\\
&C_3\triangleq\bar\kappa\,g_3(K_{\min},D),\qquad C_4\triangleq\bar\kappa\,g_4(K_{\max},D).
\end{align*}
\end{defn}
 
\begin{rem}[Role of the geometric constants]\label{rem:geom-constants}
The constants $C_1\ge 1$ and $C_2\in(0,1]$ are the upper and lower curvature-comparison constants in the law of cosines (Lemma~\ref{lemma:cosine-law}); $C_1$ is governed by $K_{\min}$ and $D$, and $C_2$ by $K_{\max}$ and $D$. The constants $C_3,C_4\ge 0$ quantify how much the logarithmic map distorts distances (Lemma~\ref{lemma:bound-diff-log}). Two limits are informative. In the flat case $K\equiv 0$, one can take $C_1=C_2=1$ and $C_3=C_4=0$, which is what makes our bounds collapse to their Euclidean counterparts (Remark~\ref{rem:flat-limit} and Section~\ref{sec:scaling}). As $D\uparrow\pi/(2\sqrt{K_{\max}})$, $C_2\downarrow 0$, which reflects the genuine loss of uniqueness of Fr\'echet means at that scale (for instance, on the sphere, points spread over a closed hemisphere need not have a unique mean). The diameter condition in Assumption~\ref{assum:manifold} is therefore not an artifact of the analysis but the natural scale at which intrinsic averaging is well posed. 
\end{rem}
 
\begin{rem}\label{rem:Frechet-mean-exist}
Under Assumption~\ref{assum:manifold}, the weighted Fr\'echet mean of
any collection of points in $\mathcal X$ exists uniquely and remains in $\mathcal X$ by \cite[Theorem~3.4.2]{wintraecken2015ambient}; see also \cite{afsari2011riemannian}.
Hence, the consensus update in Algorithm~\ref{alg:unified} is well-defined and feasible under each of its four oracles. In particular, the consensus operator $(y_1,\dots,y_n)\mapsto(x_1,\dots,x_n)$ maps $\mathcal X^n$ into $\mathcal X^n$, and iterating it never leaves $\mathcal X$.
\end{rem}
 
\begin{assumption}[Bounded subgradients]\label{assum:bounded-subgrad}
There exists \(\delta>0\) such that, for every \(i\) and every \(x\in\mathcal{X}\), \(f_i\) admits a subgradient \(s_i(x)\in\partial f_i(x)\) with \(\|s_i(x)\|\le\delta\). The map \(x\mapsto s_i(x)\) is the subgradient oracle of agent \(i\) used in \DSub. Consequently, each \(f_i\) is \(\delta\)-Lipschitz on \(\mathcal{X}\).
\end{assumption}
 
\begin{rem}\label{rem:bounded-subgrad}
The Lipschitz property in Assumption~\ref{assum:bounded-subgrad} follows from Definition~\ref{defn:subgradient} and $\|\log_x(y)\|=d(x,y)$: $f_i(y)-f_i(x)\ge-\delta\,d(x,y)$ for $x,y\in\mathcal X$, and exchanging $x$ and $y$ gives $|f_i(x)-f_i(y)|\le\delta\,d(x,y)$. We require one bounded subgradient at each point, rather than a bound on the whole set $\partial f_i(x)$, because $\partial f_i(x)$ is defined relative to $\mathcal X$ and may be unbounded at its boundary points. If $f_i$ is g-convex and continuously differentiable with $\|\mathrm{grad} f_i(x)\|\le\delta$, then $s_i=\mathrm{grad} f_i$ satisfies Assumption~\ref{assum:bounded-subgrad} by Remark~\ref{rem:subgradient}.
\end{rem}
 
\begin{assumption}[Bounded gradients]\label{assum:bounded-grad}
Each \(f_i\) is continuously differentiable on \(\mathcal{X}\), and there exists
\(\delta>0\) such that $\|\grad f_i(x)\|\le \delta$, $\forall x\in\mathcal{X},\ \forall i$. Consequently, each \(f_i\) is \(\delta\)-Lipschitz on \(\mathcal{X}\).
\end{assumption}
 
\begin{assumption}[Unbiased stochastic subgradients] \label{assum:unbiased-subgrad}
Denote by $\mathcal{F}_t$ the filtration generated by the iterates $\{\mathbf{x}^k\}_{k=1}^t$ generated by Algorithm~\ref{alg:unified}. Under \SSub, we assume that, for each $i$ and $t$, the stochastic subgradient $\hat s_i^t\in T_{x_i^t}\mathcal{M}$ satisfies
\begin{itemize}[leftmargin=2.0em,left=-1pt,itemsep=1pt, parsep=-1pt, topsep=-0pt, partopsep=-1pt]
    \item $s_i^t \triangleq \mathbb{E}\left[\hat s_i^t\mid \mathcal{F}_t\right] \in \partial f_i(x_i^t)$ and $\lVert s_i^t\rVert\le\delta$ a.s., with $\delta$ as in Assumption~\ref{assum:bounded-subgrad},
    \item $\mathbb{E}\left[\left\lVert \hat s_i^t-s_i^t\right\rVert^2 \mid \mathcal{F}_t\right] \le \theta^2$,
    \item There exists $G>0$ such that $\left\lVert \hat s_i^t\right\rVert \le G$ a.s.
\end{itemize}
\end{assumption}
For instance, if each $g_i(\cdot,\xi_i)$ is g-convex, $\xi_i^t\sim D_i$ is drawn independently of $\mathcal{F}_t$, and $\hat s_i^t$ is a subgradient of $g_i(\cdot,\xi_i^t)$ at $x_i^t$, then taking conditional expectations in its subgradient inequality yields $\mathbb{E}[\hat s_i^t\mid\mathcal{F}_t]\in\partial f_i(x_i^t)$.
 
\begin{assumption}[Unbiased stochastic gradients] \label{assum:unbiased-estimator}
Let $\mathcal{F}_t$ be as in Assumption~\ref{assum:unbiased-subgrad}. Under \SGrad, we assume that, for each $i$ and $t$,
\begin{itemize}[leftmargin=2.0em,left=-1pt,itemsep=1pt, parsep=-1pt, topsep=-0pt, partopsep=-1pt]
    \item $\mathbb{E}\left[\widehat{\mathrm{grad}} f_i(x_i^t)\mid \mathcal{F}_t\right] = \mathrm{grad} f_i(x_i^t)$,
    \item $\mathbb{E}\left[\left\lVert \widehat{\mathrm{grad}} f_i(x_i^t)-\mathrm{grad} f_i(x_i^t)\right\rVert^2 \mid \mathcal{F}_t\right] \le \theta^2$,
    \item There exists $G>0$ such that $\left\lVert \widehat{\grad} f_i(x_i^t)\right\rVert \le G$ a.s.
\end{itemize}
\end{assumption}
In the next sections, we analyze Algorithm~\ref{alg:unified} in three stages: the consensus step alone and its combination with (sub)gradient steps (Section~\ref{sec:consensus}), then nonsmooth geodesically convex objectives (Section~\ref{sec:convex}) and smooth non-geodesically-convex objectives (Section~\ref{sec:nonconvex}).
 
\section{Consensus: Linear Contraction of Exact Fr\'echet-Mean Averaging} \label{sec:consensus}
We first study the consensus step in isolation and then combine it with diminishing (sub)gradient steps. The main result of this section, Theorem~\ref{prop:true-consensus-var_x_var_y_alg_1-no-assump}, is purely geometric: it concerns one application of the exact consensus operator to an arbitrary configuration of points in $\mathcal X$, involves no step size, and requires no assumption on the trajectory.
 
\begin{theorem}[Linear contraction of exact WFM consensus]\label{prop:true-consensus-var_x_var_y_alg_1-no-assump}
Let Assumptions~\ref{assum:Network-topology} and \ref{assum:manifold} hold. Consider the consensus step of Algorithm~\ref{alg:unified} with $y_i^{t+1}\in\mathcal X$ for all $i$. Then, $\mathrm{Var}(\{ x_i^{t+1} \}_{i=1}^n) \leq \rho \mathrm{Var}(\{ y_i^{t+1} \}_{i=1}^n)$, where $\rho~=~\big(1-{C_2(1-\sigma_2(W)^2)}/({(1+C_3D^2)^2 (1+C_4D^2)^2}) \big)$.
\end{theorem}
 
\begin{rem}[Why an exact consensus step]\label{rem:why-wfm}
Linear contraction beyond Hadamard manifolds has recently been established for the one-step update $x_i^{+}=\exp_{x_i}(s\sum_j w_{ij}\log_{x_i}(y_j))$ in \cite[Thm.~III.2]{sahinoglu2025decentralized}, under the condition that the iterates remain in the domain at every iteration. Theorem~\ref{prop:true-consensus-var_x_var_y_alg_1-no-assump} differs from that result, and from the Hadamard-only analyses of \cite{chensun2024doro} and the asymptotic analysis of \cite{kraisler2023distributed}, in four respects.
\begin{enumerate}[label=(\roman*),leftmargin=1.6em,itemsep=1pt,topsep=1pt]
\item \emph{Feasibility by construction.} The exact operator maps $\mathcal X^n$ into $\mathcal X^n$ (Remark~\ref{rem:Frechet-mean-exist}), so Theorem~\ref{prop:true-consensus-var_x_var_y_alg_1-no-assump} needs no invariance assumption, and the pure consensus iteration never leaves $\mathcal X$. For the one-step update, $x_i^+$ is not a geodesic convex combination of the $y_j$: the combination is formed in $T_{x_i}\mathcal M$ and mapped back by $\exp_{x_i}$, and remaining in $\mathcal X$ must be assumed, and it can indeed fail (Example~\ref{ex:exact-one-step}).
\item \emph{No consensus step size, and an explicit factor.} The factor $\rho$ depends only on $(K_{\min},K_{\max},D,\sigma_2(W))$. A one-step factor necessarily depends on $s$; even in Euclidean space, the one-step operator is the lazy matrix $(1-s)I+sW$, whose contraction factor $1-s(1-\lambda_2(W))$ is strictly larger than $\sigma_2(W)$ for every $s<1$ when $W\succeq 0$.
\item \emph{Diminishing consensus steps do not resolve the difficulty.} Letting the consensus step size decay keeps one-step iterates close to their base points, but sacrifices the linear rate. A disagreement recursion $A_{t+1}\le(1-cs_t)A_t+\eta_t\delta$ yields only $A_t=\mathcal O(\eta_t/s_t)$, which does not vanish for $s_t\propto t^{-a}$, $a\in(1/2,1]$, and $\eta_t\propto t^{-1/2}$. The exact step avoids this trade-off: feasibility comes from Remark~\ref{rem:Frechet-mean-exist}, and $\rho$ is fixed.
\item \emph{Sharpness in the flat limit.} The factor $\rho$ reduces to the best possible Euclidean factor when $K\equiv 0$ (Remark~\ref{rem:flat-limit}).
\end{enumerate}
Beyond these properties of the operator, our analysis also exploits exactness. 
In the proof of Theorem~\ref{prop:true-consensus-var_x_var_y_alg_1-no-assump}, it yields, for every agent $i$ and every anchor point $z\in\mathcal X$,
\begin{equation}\label{eq:variance-ineq}
\begin{split}
d^2(x_i^{t},z){+}C_2\sum_{j=1}^n w_{ij}\,d^2(x_i^{t},y_j^{t}){\le}\sum_{j=1}^n w_{ij}\,d^2(y_j^{t},z),
\end{split}
\end{equation}
a positive-curvature version of Sturm's variance inequality for barycenters \cite{sturm2003probability}, which is recovered when $C_2=1$. With ${z=x_\ast}$, \eqref{eq:variance-ineq} shows that the consensus step never increases the total squared distance to the minimizer; this is the property that keeps the potential of the geodesically convex analysis nonincreasing across the consensus step (Section~\ref{sec:convex}). Similarly, with $z=\bar y^t$, it is the key to the nonincreasing potential of the smooth analysis (Section~\ref{sec:nonconvex}).
\end{rem}
 
\begin{rem}[Theorem~\ref{prop:true-consensus-var_x_var_y_alg_1-no-assump} is sharp]\label{rem:flat-limit}
If $K\equiv 0$ on~$\mathcal X$, then $C_2=1$ and $C_3=C_4=0$ (Remark~\ref{rem:geom-constants}), and Theorem~\ref{prop:true-consensus-var_x_var_y_alg_1-no-assump} gives $\rho=\sigma_2(W)^2$. In this case, the consensus step is $\mathbf x^{t+1}=W\mathbf y^{t+1}$, and since $W$ is symmetric and doubly stochastic, the deviation from the mean contracts by exactly $\sigma_2(W)$ along the corresponding singular vector. Hence $\sigma_2(W)^2$ is the best factor achievable by one round of averaging with $W$. For $K\not\equiv 0$, the factor deviates from this value only through $C_2/[(1+C_3D^2)^2(1+C_4D^2)^2]$, which tends to $1$ as $D\to 0$ (Section~\ref{sec:scaling}).
\end{rem}
 
The next example shows that the effect of curvature in Theorem~\ref{prop:true-consensus-var_x_var_y_alg_1-no-assump} is genuine, and it makes the advantages of the exact step listed in Remark~\ref{rem:why-wfm} concrete.

\begin{exmp}[Exact versus one-step consensus]\label{ex:exact-one-step}
First, on the unit sphere, place four agents at distance $a\in(0,\pi/4)$ from a point $o$, in directions successively $90^\circ$ apart, on a cycle with weights $\frac12$ (self) and $\frac14$ (neighbors), so that $\sigma_2(W)=\frac12$. By symmetry, the network Fr\'echet mean stays at $o$, and each output lies on the geodesic through $o$ and its input, at signed distance $b$ from $o$. The local cost is $\phi(b)=\frac14[(a-b)^2+d(b)^2]$ with $\cos d(b)=\cos a\cos b$, and therefore $2\phi'(b)=b-a+\tan b\;d(b)\cot d(b)$. Since $\tau\mapsto\tau\cot\tau$ is decreasing on $(0,\pi/2)$ and $d(a/2)>a/2$, we have $\phi'(a/2)<0<\phi'(a)$, so the exact output satisfies $b_\ast\in(a/2,a)$. Hence the variance ratio $b_\ast^2/a^2$ exceeds $\sigma_2(W)^2$. In other words, the factor established on Hadamard manifolds in \cite{chensun2024doro} fails under positive curvature, and some curvature-induced loss, as in Theorem~\ref{prop:true-consensus-var_x_var_y_alg_1-no-assump}, is unavoidable. Moreover, the one-step output satisfies $b_s=a-s\phi'(a)>b_\ast$ for every $s\in(0,1]$, because $\phi''<1$ on $[b_\ast,a]$. Thus, on this configuration, the exact step contracts the variance strictly more than the one-step update for every such $s$. For instance, $a=0.65$ gives the ratios $0.291$ (exact), $0.332$ ($s=1$), and $0.621$ ($s=0.5$).

Second, a one-step update can leave $\mathcal X$, whereas the exact step cannot. Indeed, in the hyperbolic plane ($K\equiv-1$), let $\mathcal X$ be a geodesic triangle with two sides of length $5$ meeting at $120^\circ$, with agents at its vertices and weight $\frac14$ on each of these two sides. With $s=\frac12$, the apex moves by $0.625$ along its bisector, although the opposite side lies at distance $\operatorname{artanh}(\tanh(5)/2)<0.55$.
\end{exmp}

We now combine the contraction with the (sub)gradient steps of Algorithm~\ref{alg:unified}, which yields an $\mathcal O(1/t)$ rate for the Fr\'echet variance under $\eta_t=\eta_0/\sqrt t$.
 
\begin{theorem}[Deterministic Consensus Convergence] \label{thm:deterministic-consensus}
Let Assumptions~\ref{assum:Network-topology} and \ref{assum:manifold} hold, together with Assumption~\ref{assum:bounded-subgrad} under \DSub{} or Assumption~\ref{assum:bounded-grad} under \DGrad. Let us proceed Algorithm~\ref{alg:unified} with a deterministic oracle (\DSub{} or \DGrad) with \(x_i^1=x^1\in\mathcal{X}\) for all \(i\) and the (sub)gradient step-size $\eta_t = {\eta_0}/{\sqrt{t}}$, for all $t \in \{ 1,...,T \}$ and $\eta_0 \triangleq \min\left\{1,{D}/{\delta}\right\}$. Assume that all iterates $x_i^t, y_i^{t} \in \mathcal{X}$. Then,
\begin{align}
\mathrm{Var}(\{ x_i^{t+1} \}_i) \leq {\eta_0^2\delta^2 \rho C_{\sqrt{\rho}}^2}/{t} = \mathcal{O}\left( 1/t\right),
\end{align}
where the constant $C_r  \triangleq  \big( {\sqrt{2}}/{(1-r)} - {2\sqrt{2}}/{(e \ln r)} \big)$, for $r\in (0,1)$, and $\rho$ is defined in Theorem~\ref{prop:true-consensus-var_x_var_y_alg_1-no-assump}.
\end{theorem}
 
\begin{theorem}[Stochastic Consensus Convergence] \label{thm:stochastic-consensus}
Let Assumptions~\ref{assum:Network-topology} and \ref{assum:manifold} hold, together with Assumptions~\ref{assum:bounded-subgrad} and \ref{assum:unbiased-subgrad} under \SSub{} or Assumptions~\ref{assum:bounded-grad} and \ref{assum:unbiased-estimator} under \SGrad. Let us proceed Algorithm~\ref{alg:unified} with a stochastic oracle (\SSub{} or \SGrad) with \(x_i^1=x^1\in\mathcal{X}\) for all \(i\) and the (sub)gradient step-size $\eta_t = {\eta_0}/{\sqrt{t}}$, for all $t \in \{ 1,...,T \}$ and $0<\eta_0\le D/G$. Assume that all iterates $x_i^t, y_i^{t} \in \mathcal{X}$. Then,
\begin{align}
\mathbb{E}\big[\mathrm{Var}(\{x_i^{t+1}\}_i)\big]
\le {\eta_0^2M^2\rho C_{\sqrt{\rho}}^2}/{t}
= \mathcal{O}\left({1}/{t}\right),
\end{align}
where $M\triangleq\sqrt{\delta^2+\theta^2}$, and $\rho$ and $C_r$ are defined in Theorems~\ref{prop:true-consensus-var_x_var_y_alg_1-no-assump} and~\ref{thm:deterministic-consensus}, respectively.
\end{theorem}
 
\begin{rem}[On the condition that the iterates remain in $\mathcal X$]\label{rem:invariance}
Theorem~\ref{prop:true-consensus-var_x_var_y_alg_1-no-assump} requires no invariance condition. Theorems~\ref{thm:deterministic-consensus}-\ref{thm:nonconvex-stochastic} assume that all iterates remain in $\mathcal X$. Since $x_i^{t+1}\in\mathcal X$ holds automatically (Remark~\ref{rem:Frechet-mean-exist}), this requirement concerns only the gradient half-step, which starts in $\mathcal X$ and moves a distance at most $\eta_t\delta$ (or $\eta_tG$). When $K_{\max}>0$, a bounded domain is unavoidable for any intrinsic method that relies on unique logarithms and unique Fr\'echet means (Remark~\ref{rem:geom-constants}). One-step consensus methods must assume invariance for both half-steps \cite[Thm.~III.2]{sahinoglu2025decentralized}; the exact step removes the requirement for the consensus half-step.
\end{rem}

\section{Nonsmooth Geodesically Convex Objectives} \label{sec:convex}

We now turn to Problem~\eqref{prob:centralized-stochastic} with geodesically convex, possibly nonsmooth, local objectives, accessed through Riemannian subgradients. This regime includes decentralized Riemannian medians and other robust estimators on manifolds, for which differentiability fails exactly at the data points.
 
\begin{theorem}[Deterministic Nonsmooth Convex] \label{thm:convex-deterministic}
Let Assumptions~\ref{assum:Network-topology}, \ref{assum:manifold}, and
\ref{assum:bounded-subgrad}
hold. Assume each \(f_i\) is geodesically
convex, possibly nonsmooth, on \(\mathcal{X}\) (Definition~\ref{defn:g-convex}). Let
$\{x_i^t\}_{t=1}^{T+1}$ and $\{y_i^{t}\}_{t=1}^{T+1}$ be generated by Algorithm~\ref{alg:unified} with the subgradient oracle \DSub{}
with \(x_i^1=x^1\in\mathcal{X}\) for all \(i\), $\eta_t={\eta_0}/{\sqrt{t}}$, with $\eta_0 \triangleq \min\left\{1,{D}/{\delta}\right\}$ for $t \in \{1,\ldots,T \}$. Recall $\rho$ and $C_{\sqrt{\rho}}$ from Theorems~\ref{prop:true-consensus-var_x_var_y_alg_1-no-assump} and~\ref{thm:deterministic-consensus}, assume that all iterates $x_i^t, y_i^{t} \in \mathcal{X}$, and let $x_\ast\in\mathcal X$ be a minimizer of~\eqref{prob:centralized-stochastic}. Then, for every $T\geq 1$,
\begin{align*}
\frac{1}{T}\sum_{t=1}^T \big(F(\bar{x}^t)-F(x_\ast)\big)
\le
\frac{D^2}{2\eta_0\sqrt{T}}
+\frac{\eta_0\delta^2\big(2\sqrt{\rho}\,C_{\sqrt{\rho}}+C_1\big)}{\sqrt{T}}.
\end{align*}
Consequently, $\min_{1\le t\le T}F(\bar{x}^t)-F(x_\ast)=\mathcal O\big(1/\sqrt{T}\big)$.
\end{theorem}
 
\begin{theorem}[Stochastic Nonsmooth Convex]\label{thm:convex-stochastic}
Let Assumptions~\ref{assum:Network-topology}, \ref{assum:manifold},
\ref{assum:bounded-subgrad}, and \ref{assum:unbiased-subgrad} hold. Assume each \(f_i\) is geodesically
convex, possibly nonsmooth, on \(\mathcal{X}\) (Definition~\ref{defn:g-convex}). Let
$\{x_i^t\}_{t=1}^{T+1}$ and $\{y_i^{t}\}_{t=1}^{T+1}$ be generated by Algorithm~\ref{alg:unified} with the stochastic subgradient oracle \SSub{} and \(x_i^1=x^1\in\mathcal{X}\) for all \(i\), $\eta_t={\eta_0}/{\sqrt{t}}$, with $\eta_0 \triangleq \min\left\{1,{D}/{G}\right\}$ for $t \in \{1,\ldots,T \}$. Assume that all iterates $x_i^t, y_i^{t} \in \mathcal{X}$, and let $x_\ast\in\mathcal X$ be a minimizer of~\eqref{prob:centralized-stochastic}. Then, for every horizon $T\geq 1$,
\begin{align*}
&\frac{1}{T}\sum_{t=1}^T \mathbb{E}\big[F(\bar{x}^t)-F(x_\ast)\big]
\le
\frac{D^2}{2\eta_0\sqrt{T}}
\\
&\quad \quad +
\frac{\eta_0\bigl(2\delta M\sqrt\rho\,C_{\sqrt\rho}+C_1M^2\bigr)}{\sqrt{T}},
\end{align*}
where $\rho$, $C_{\sqrt\rho}$, and $M$ are as in Theorems~\ref{prop:true-consensus-var_x_var_y_alg_1-no-assump}-\ref{thm:stochastic-consensus}. Consequently, $\min_{1\le t\le T}\mathbb{E}\big[F(\bar{x}^t)-F(x_\ast)\big]=\mathcal O\big(1/\sqrt{T}\big)$.
\end{theorem}
 
\begin{rem}[A log-free rate]\label{rem:log-free}
Theorems~\ref{thm:convex-deterministic}-\ref{thm:convex-stochastic} attain $\mathcal O(T^{-1/2})$ under the horizon-independent schedule $\eta_t=\eta_0/\sqrt t$, without a logarithmic factor. The only previous exact rate for static geodesically convex problems with intrinsic methods is $\widetilde{\mathcal O}(T^{-1/2})$, for smooth objectives \cite{nguyen2026intrinsic}, and the online bounds of \cite{chensun2024doro,sahinoglu2025decentralized,cai2026curvature} avoid the logarithm only through a step size tuned to the horizon (Table~\ref{tab:intrinsic_comparison}). The order $T^{-1/2}$ cannot be improved even by centralized first-order methods on nonsmooth Lipschitz convex problems \cite{nesterov2018lectures}. The logarithm is removed by summing the one-iteration bounds with uniform weights (Lemma~\ref{lemma:bounded-potential}), which is possible because the potential $\frac{1}{2n}\sum_id^2(x_i^t,x_\ast)$ never exceeds $D^2/2$; the price is that the leading term involves $D^2$ instead of the initial distance.
\end{rem}

\begin{rem}[Nonsmoothness]\label{rem:nonsmooth-convex}
Theorems~\ref{thm:convex-deterministic}-\ref{thm:convex-stochastic} use only the subgradient inequality of Definition~\ref{defn:subgradient} and the bounds in Assumptions~\ref{assum:bounded-subgrad} and~\ref{assum:unbiased-subgrad}; neither differentiability nor smoothness is required. Since $\mathrm{grad} f_i(x)\in\partial f_i(x)$ for continuously differentiable g-convex $f_i$ (Remark~\ref{rem:subgradient}), the same bounds hold for \DGrad{} and \SGrad{} on smooth g-convex objectives.
\end{rem}
 
\begin{exmp}[Decentralized Riemannian median]\label{rem:median}
Let $f_i(x)=\frac{1}{m_i}\sum_{j=1}^{m_i}d(x,a_{ij})$ with data $a_{ij}\in\mathcal X$. Under Assumption~\ref{assum:manifold}, each $d(\cdot,a_{ij})$ is g-convex on $\mathcal X$ \cite{afsari2011riemannian,yang2010riemannian}, smooth away from $a_{ij}$ with gradient $-\log_x(a_{ij})/d(x,a_{ij})$, and has the subgradient $0$ at $x=a_{ij}$. Hence Assumption~\ref{assum:bounded-subgrad} holds with $\delta=1$, and drawing one data point uniformly at random per iteration yields a stochastic subgradient satisfying Assumption~\ref{assum:unbiased-subgrad} with $G=\theta=1$. Theorems~\ref{thm:convex-deterministic} and~\ref{thm:convex-stochastic} therefore give exact $\mathcal O(T^{-1/2})$ guarantees for decentralized medians of directions, rotations, subspaces, and covariance matrices, a robust alternative to the Fr\'echet mean in the presence of outlying data or faulty agents \cite{fletcher2009geometric,pillutla2022robust}, without any smoothing of the objective.
\end{exmp}
 
\begin{rem}[A computable output]\label{rem:geodesic-average}
Theorems~\ref{thm:convex-deterministic}-\ref{thm:convex-stochastic} bound {the average} of $F(\bar x^t)$, where $\bar x^t$ is not computed by any agent. A computable output with the same rate is obtained by geodesic averaging. {Let agent $i$ set $\hat x_i^1=x_i^1$ and
\begin{equation*}
\hat x_i^{t+1}=\exp_{\hat x_i^t}\Big(\tfrac{1}{t+1}\log_{\hat x_i^t}\big(x_i^{t+1}\big)\Big),
\end{equation*}
which lies in $\mathcal X$ because $\mathcal X$ is geodesically convex. Since $F$ is g-convex on $\mathcal X$, $F(\hat x_i^{t+1})\le\frac{t}{t+1}F(\hat x_i^t)+\frac{1}{t+1}F(x_i^{t+1})$, and induction gives $F(\hat x_i^T)\le\frac1T\sum_{t=1}^TF(x_i^t)$. Since $F$ is $\delta$-Lipschitz and $d^2(x_i^t,\bar x^t)\le n\,\mathrm{Var}(\{x_j^t\})$, we also have $F(x_i^t)\le F(\bar x^t)+\delta\sqrt{n}\,\mathrm{Var}(\{x_j^t\})^{1/2}$. Hence
\begin{align*}
F(\hat x_i^T)-F(x_\ast)&\le\frac1T\sum_{t=1}^T\big(F(\bar x^t)-F(x_\ast)\big)\\
&\quad +\frac{\delta\sqrt n}{T}\sum_{t=1}^T\mathrm{Var}(\{x_j^t\})^{1/2}.
\end{align*}
The last sum is at most $2\eta_0\delta\sqrt\rho\,C_{\sqrt\rho}\sqrt T$ (see the proof of Theorem~\ref{thm:convex-deterministic}). Combined with Theorem~\ref{thm:convex-deterministic}, this yields $F(\hat x_i^T)-F(x_\ast)=\mathcal O(T^{-1/2})$ for every agent, with the network-dependent term inflated by at most a factor $1+\sqrt n$.} The stochastic case is analogous, using Theorems~\ref{thm:stochastic-consensus} and~\ref{thm:convex-stochastic} and Jensen's inequality.
\end{rem}

\section{Smooth Non-Geodesically-Convex Objectives}\label{sec:nonconvex}
We finally drop the geodesic convexity assumption and consider $L$-smooth local objectives accessed via Riemannian gradients. This is the regime of decentralized PCA, Bures-Wasserstein barycenters, and Fr\'echet regression with signed weights (Table~\ref{tab:applications}), and it is the regime for which no exact finite-time intrinsic guarantee was previously available (Table~\ref{tab:intrinsic_comparison}). Since global minimization is generally intractable, we measure progress by the Riemannian gradient norm of the global objective evaluated at the network's Fr\'echet mean.
 
\begin{theorem}[Deterministic Nonconvex] \label{thm:nonconvex-deterministic} Let Assumptions~\ref{assum:Network-topology}, \ref{assum:manifold}, and \ref{assum:bounded-grad} hold. Assume that each function $f_i$ is $L-$smooth, for every $i \in \{ 1, \ldots,n \}$. Let $\{x_i^t\}_{t=1}^{T+1}$ and $\{y_i^t\}_{t=1}^{T+1}$ be generated by Algorithm~\ref{alg:unified} with the gradient oracle \DGrad, with $x_i^1=x^1\in\mathcal{X}$ for all $i$, and let $ \eta_t=\frac{\eta_0}{\sqrt{t}}, \text{ with $\eta_0 \triangleq \min\left\{1,{D}/{\delta}\right\}$ for } t=1,\ldots,T.$ Assume that all iterates remain in $\mathcal{X}$. Recall $\rho$ and $C_{\sqrt{\rho}}$ from Theorems~\ref{prop:true-consensus-var_x_var_y_alg_1-no-assump} and~\ref{thm:deterministic-consensus}, respectively, and define $F_{\inf} \triangleq \inf_{x\in\mathcal{X}}F(x)>-\infty$. Then, for every $T\geq 1$,
\begin{align} &\frac{1}{T}\sum_{t=1}^{T}\left\|\grad F(\bar{x}^t)\right\|^2 \leq \;
\frac{\delta D+LD^2/(2C_2)} {\eta_0\sqrt{T}} \nonumber \\
&\quad \quad + \frac{\eta_0L\delta^2 \left[ 2\left(2+1/C_2\right)\sqrt\rho\, C_{\sqrt{\rho}} +1+1/C_2 \right]}{\sqrt{T}}.
\label{ineq:nonconvex-final-rate}
\end{align}
Consequently, $\min_{1\leq t\leq T} \left\|\grad F(\bar{x}^t)\right\|^2 = \mathcal{O}\left( 1/\sqrt{T} \right).$
\end{theorem}
 
\begin{theorem}[Stochastic Nonconvex]
\label{thm:nonconvex-stochastic}
Let Assumptions~\ref{assum:Network-topology},
\ref{assum:manifold}, \ref{assum:bounded-grad}, and
\ref{assum:unbiased-estimator} hold. Assume that each local objective
$f_i$ is $L$-smooth on $\mathcal{X}$. Let $\{x_i^t\}_{t=1}^{T+1}$ and
$\{y_i^t\}_{t=1}^{T+1}$ be generated by Algorithm~\ref{alg:unified} with the stochastic gradient oracle \SGrad, with
$x_i^1=x^1\in\mathcal{X}$ for all $i$, and let
$\eta_t=\frac{\eta_0}{\sqrt{t}},$ for $0<\eta_0\leq \frac{D}{G}$.
Assume that all iterates remain in $\mathcal{X}$ and define
$F_{\inf} \triangleq \inf_{x\in\mathcal{X}}F(x)>-\infty.$ Recall $\rho$, $C_{\sqrt\rho}$, and $M$ from Theorems~\ref{prop:true-consensus-var_x_var_y_alg_1-no-assump}-\ref{thm:stochastic-consensus}. Then, for every $T\geq1$,
\begin{align*}
&\frac{1}{T} \sum_{t=1}^T \mathbb{E}\left[ \|\grad F(\bar{x}^t)\|^2 \right] \leq \frac{\delta D+LD^2/(2C_2)}{\eta_0\sqrt{T}} \notag \\
&\quad \quad+ \frac{\eta_0LM \left[ 2(2\delta+M/C_2)\sqrt\rho\,C_{\sqrt\rho} +(1+1/C_2)M \right]}{\sqrt{T}}.
\end{align*}
Consequently,
$
\min_{1\leq t\leq T}
\mathbb{E} \, \left[
\|\grad F(\bar{x}^t)\|^2
\right]
{=}
\mathcal{O}\left(
1/\sqrt{T}
\right).$
\end{theorem}
\begin{rem}\label{rem:nonconvex-first}
To our knowledge, Theorems~\ref{thm:nonconvex-deterministic}-\ref{thm:nonconvex-stochastic} are the first exact finite-time stationarity guarantees for intrinsic decentralized Riemannian optimization with smooth non-geodesically-convex objectives; existing intrinsic results are asymptotic \cite{shah2017distributed,asgharivaskasi2025riemannian} or converge only to a neighborhood of size $\mathcal O(\alpha^2)+\mathcal O(\alpha^2\mu^2)$ \cite{wang2025distributed}. The rate $\mathcal O(T^{-1/2})$ is the one expected from Euclidean decentralized gradient methods with step sizes proportional to $t^{-1/2}$ under bounded gradients \cite{zeng2018nonconvex,lian2017can}, and it requires no geodesic convexity, no Polyak-{\L}ojasiewicz-type condition, and no retraction or embedding. Since the averaged sequence of Euclidean analyses has no Riemannian counterpart (challenge (C1)), the proof tracks the bounded network potential $\frac1n\sum_{i}F(x_i^t)+\frac{L}{2C_2}\mathrm{Var}(\{x_i^t\})$, which the exact consensus step never increases, sums its one-iteration descent with uniform weights (Lemma~\ref{lemma:bounded-potential}), and needs no recursion for $\bar x^t$.
\end{rem}
 
\begin{rem}[Stationarity at every agent]\label{rem:agent-stationarity}
The guarantees are stated at the Fr\'echet mean $\bar x^t$, which no agent computes, but they transfer to the agents' own iterates. By the transported Lipschitz property, $\frac1n\sum_i\|\mathrm{grad}F(x_i^t)\|^2\le 2\|\mathrm{grad}F(\bar x^t)\|^2+2L^2\mathrm{Var}(\{x_i^t\})$. By Theorem~\ref{thm:deterministic-consensus} and Lemma~\ref{lemma:bounded-potential}(ii), $\frac1T\sum_{t\le T}\mathrm{Var}(\{x_i^t\})\le4\eta_0^2\delta^2\rho C_{\sqrt\rho}^2/\sqrt T$, so Theorem~\ref{thm:nonconvex-deterministic} yields $\min_{t\le T}\frac1n\sum_i\|\mathrm{grad}F(x_i^t)\|^2=\mathcal O(T^{-1/2})$. The stochastic case follows in the same way from Theorems~\ref{thm:stochastic-consensus} and~\ref{thm:nonconvex-stochastic}.
\end{rem}
 
\section{Euclidean Consistency, Network Scaling, and the Price of Curvature}\label{sec:scaling}
The constants in Theorems~\ref{thm:deterministic-consensus}-\ref{thm:nonconvex-stochastic} are explicit, which allows us to separate the effect of the network from the effect of the geometry and to compare our bounds directly with their Euclidean counterparts. Define the \emph{geometric distortion factor}
\begin{equation}\label{eq:kappa}
\kM \triangleq \frac{C_2}{(1+C_3D^2)^2(1+C_4D^2)^2}\in(0,1],
\end{equation}
and the \emph{spectral gap} $\gamma \triangleq 1-\sigma_2(W)\in(0,1]$.
Then $1-\rho=\kM(1-\sigma_2(W)^2)\in[\kM\gamma,\,2\kM\gamma]$. Since $1-\sqrt\rho=(1-\rho)/(1+\sqrt\rho)\ge(1-\rho)/2$ and $-\ln r\ge 1-r$ for $r\in(0,1)$, the constant of Theorem~\ref{thm:deterministic-consensus} satisfies
\begin{equation}\label{eq:C-bound}
C_{\sqrt\rho}\le{\sqrt2\,(1+2/e)}/{(1-\sqrt\rho)}\le{c_0}/{(\kM\,\gamma)},
\end{equation}
where $c_0 \triangleq 2\sqrt2\,(1+2/e)<5$ is an absolute constant.
Substituting~\eqref{eq:C-bound} and $\rho\le 1$ into Theorems~\ref{thm:deterministic-consensus}, \ref{thm:convex-deterministic}, and~\ref{thm:nonconvex-deterministic} gives the following network-explicit forms of the deterministic bounds:

\begin{align}
&\mathrm{Var}(\{x_i^{t+1}\})\le\frac{c_0^2\,\eta_0^2\delta^2}{\kM^2\gamma^2\,t},\label{eq:scaling-consensus}\\
&\frac1T\sum_{t=1}^T\big(F(\bar{x}^t){-}F(x_\ast)\big)\le\frac{D^2}{2\eta_0\sqrt T} {+}\frac{\eta_0\delta^2}{\sqrt T}\Big(\frac{2c_0}{\kM\gamma}{+}C_1\Big),\label{eq:scaling-convex}\\
&\frac1T\sum_{t=1}^T\|\mathrm{grad}F(\bar x^t)\|^2\le \frac{\delta D+LD^2/(2C_2)}{\eta_0\sqrt T}\nonumber\\
&\qquad\qquad+\frac{\eta_0L\delta^2}{\sqrt T}\Big(\frac{2(2+1/C_2)\,c_0}{\kM\gamma}+1+\frac1{C_2}\Big).\label{eq:scaling-nonconvex}
\end{align}
 
When $K\equiv 0$, we have $\kM=1$ and $C_1=C_2=1$, Algorithm~\ref{alg:unified} reduces to the adapt-then-combine form of decentralized (sub)gradient descent \cite{nedic2009distributed,chen2012diffusion}, and~\eqref{eq:scaling-consensus}-\eqref{eq:scaling-convex} take the form of the corresponding Euclidean bounds, while~\eqref{eq:scaling-nonconvex} attains the same Euclidean rate $\mathcal O(T^{-1/2})$ in $T$. The root-mean-square disagreement $\mathcal O(\eta_t\delta/\gamma)$ is the classical consensus error of decentralized gradient descent with bounded (sub)gradients \cite{nedic2009distributed,yuan2016convergence}. The network-dependent term scales as $1/\gamma$ in the convex bound \cite{duchi2012dual} and, likewise, in the nonconvex bound. In the smooth nonconvex case, Euclidean analyses can further confine the gap to terms of order $1/T$ \cite{lian2017can}, because they track the averaged dynamics that, by (C1), have no counterpart on a manifold. For the lazy Metropolis weights, $\gamma\ge 1/(71n^2)$ for every connected graph \cite{olshevsky2017linear,nedic2018network}, so these terms are at worst $\mathcal O(n^2/\kM)$ and $\mathcal O(n^2/(C_2\kM))$. This worst case is attained by cycles and paths, for which $\gamma=\Theta(1/n^2)$, whereas two-dimensional grids and expanders have $\gamma=\Theta(1/n)$ and $\gamma=\Theta(1)$, respectively \cite{duchi2012dual,nedic2018network}.
 
Curvature changes neither the rate in $T$ nor the dependence on the graph. It only shrinks the effective spectral gap from $\gamma$ to $\kM\gamma$ and inflates the error of each (sub)gradient step by the factor $C_1$ in the convex bound and the constants of the nonconvex bound by at most the factor $1/C_2$, and all these quantities depend only on $(K_{\min},K_{\max},D)$. As $D\to 0$, $\kM\to 1$ and $C_1,C_2\to 1$, so in a small domain the method behaves like its Euclidean counterpart; as $D\uparrow\pi/(2\sqrt{K_{\max}})$, $\kM\downarrow 0$, in agreement with the loss of uniqueness of Fr\'echet means at that scale (Remark~\ref{rem:geom-constants}). Finally, the stochastic bounds depend on the network only through the same factor $\sqrt\rho\,C_{\sqrt\rho}$, so they scale with the graph in exactly the same way.
 
\section{Numerical Analysis} \label{sec:numerical}
We evaluate Algorithm~\ref{alg:unified} in the two optimization regimes of our theory, both on positively curved manifolds that fall outside the scope of Hadamard-manifold analyses: a nonsmooth geodesically convex problem, the decentralized Riemannian median on $SE(3)$ (Theorems~\ref{thm:convex-deterministic}-\ref{thm:convex-stochastic}), and a smooth non-geodesically-convex problem, decentralized principal component analysis on the sphere (Theorems~\ref{thm:nonconvex-deterministic}-\ref{thm:nonconvex-stochastic}). Both experiments are designed to isolate the effect of the consensus operator: we compare the exact Fr\'echet-mean step with a one-step Log-Exp step while keeping the oracles, data, and step-size schedule identical.

\textbf{Common setup:} In both experiments, $N=1000$ observations are organized into 100 base groups of 10 observations. The same global dataset is used for all network sizes $n\in\{20,50,100\}$: for $n=100$, each agent receives one base group; for $ n=50$ and $ n=20$, two and five consecutive base groups are combined, respectively. All agents are initialized at a common point. We compare deterministic and stochastic versions of Algorithm~\ref{alg:unified} (\texttt{Ours-Det}, \texttt{Ours-Stoch}) with the corresponding methods that use a single intrinsic diffusion consensus step \cite{nguyen2026intrinsic} (\texttt{Diff-Det}, \texttt{Diff-Stoch}). The deterministic methods use all local observations, while the stochastic methods sample one local observation per agent at each iteration, with the same samples for both stochastic methods. The exact consensus step is computed by the inner Riemannian gradient descent of Section~\ref{sec:Algorithm} up to a tolerance of $10^{-10}$. We consider Erd\H{o}s-R\'enyi graphs with edge probability $p=0.3$ and cycle graphs with symmetric Metropolis weights, and run each method for $T=200$ iterations with $\eta_t=\eta_0/\sqrt t$. Hyperparameters are selected separately for each method, topology, and number of agents: among configurations within $1\%$ of the minimum final accuracy, we select the one with the smallest final consensus error. We measure network agreement by the Fr\'echet variance and optimization accuracy by the quantity in the corresponding guarantee, namely the optimality gap $F(\bar x^t){-}F(x_\ast)$ for the median and $\|\operatorname{grad}F(\bar{x}^{t})\|^2$ for PCA.

\begin{figure*}[t]
\centering
\includegraphics[width=\textwidth]{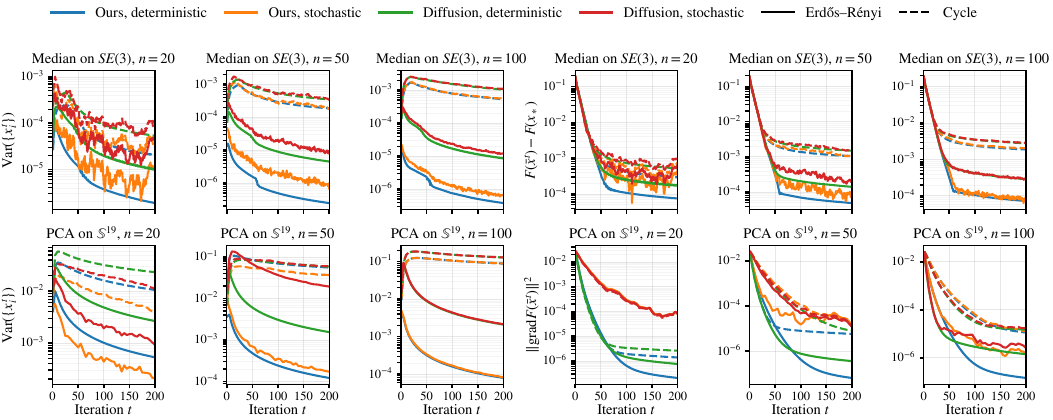}
  \caption{Decentralized Riemannian median on $SE(3)$ (top row) and decentralized PCA on $\mathbb S^{19}$ (bottom row). In each row, the first three panels show the consensus variance and the last three panels show the accuracy measure (optimality gap for the median, squared global Riemannian gradient norm for PCA), for $n=20$, $50$, and $100$ agents from left to right. Solid and dashed lines correspond to Erd\H{o}s-R\'enyi and cycle graphs, respectively.}
  \label{fig:experiments}

\end{figure*}

\subsection{Decentralized Riemannian Median on $SE(3)$}

We equip $SE(3)=SO(3)\times\mathbb R^3$ with the left-invariant product metric \cite{park1995distance,zefran1998generation}, for which $\exp_{(R,p)}(\omega,v)=(R\exp(\hat\omega),p+v)$ and $d^2\big((R,p),(Q,q)\big)=\vartheta(R,Q)^2+\|p-q\|^2$, where $\vartheta(R,Q)$ is the rotation angle of $R^\top Q$ and $\hat\omega$ the skew-symmetric matrix of $\omega\in\mathbb R^3$; its sectional curvature satisfies $0\le K\le 1/4$ \cite{milnor1976curvatures} and its injectivity radius is $\pi$. We take $\mathcal X=\{(R,p):\vartheta(I,R)\le0.95,\ \|p\|\le0.85\}$, a geodesically convex set of diameter $D=2(0.95^2+0.85^2)^{1/2}\approx2.55<\pi=\pi/(2\sqrt{K_{\max}})$, so that Assumption~\ref{assum:manifold} holds with $C_1=1$ and $C_2=\sqrt{K_{\max}}D\cot(\sqrt{K_{\max}}D)\approx0.39$. Agents cooperatively compute the geometric median $\min_{x\in\mathcal X}F(x)=\frac1N\sum_{k=1}^Nd(x,a_k)$ of $N=1000$ poses, using the subgradient oracles \DSub{} and \SSub{} of Remark~\ref{rem:median}, for which $\delta=G=\theta=1$. The 100 base groups consist of~25 groups located at $x_\ast=(I,0)$, 55 groups of symmetric pairs $\exp_{x_\ast}(\pm\zeta)$ with $\|\zeta\|\in[0.06,0.18]$, and 20 outlier groups within distance $0.08$ of $(\exp(0.5\,\hat e_1),0.4\,e_2)$, i.e., at distance $0.57$-$0.70$ from $x_\ast$. The groups are randomly permuted before being assigned to agents; for $n=100$, twenty agents therefore hold only outliers. By construction, the subgradients of the symmetric pairs cancel at $x_\ast$ and the coincident points outweigh the outliers, so $0\in\partial F(x_\ast)$; a centralized Weiszfeld run confirms this minimizer to $10^{-12}$. All agents start at $x^1=(\exp(0.25\,\hat e_2),0.15\,e_3)$, with $F(x^1)-F(x_\ast)\approx0.19$. We select hyperparameters by the final optimality gap, since the norm of a subgradient does not vanish for nonsmooth objectives. We verified that the iterates of all 1080 runs remain in $\mathcal X$, so the invariance condition of Theorems~\ref{thm:convex-deterministic}-\ref{thm:convex-stochastic} holds a posteriori and no run is excluded. The selected step sizes are $\eta_0=0.05$ for all methods and $s=0.5$ for all diffusion methods.

The first two columns of Fig.~\ref{fig:experiments} show that the exact consensus step improves both network agreement and optimization accuracy. On Erd\H{o}s-R\'enyi graphs, \texttt{Ours-Det} attains final Fr\'echet variances of $1.9\times10^{-6}$, $2.5\times10^{-7}$, and $3.8\times10^{-7}$ for $n=20$, $50$, and $100$, between $5$ and $23$ times smaller than those of \texttt{Diff-Det}, and final optimality gaps of $7.5\times10^{-5}$, $4.9\times10^{-5}$, and $7.2\times10^{-5}$, between $2.2$ and $4$ times smaller. The same ordering holds with stochastic subgradients: on Erd\H{o}s-R\'enyi graphs, \texttt{Ours-Stoch} reduces the final gap of \texttt{Diff-Stoch} by factors between $1.4$ and $3.2$. On cycle graphs, all methods slow down as $n$ increases, and the advantage of the exact step in both final metrics narrows to factors between $1.4$ and $2.6$, consistently with the decay of the spectral gap discussed in Section~\ref{sec:scaling}. Extending the runs to $T=1000$ further decreases the gap of \texttt{Ours-Det} on Erd\H{o}s-R\'enyi graphs to $3.3\times10^{-5}$, $2.2\times10^{-5}$, and $3.2\times10^{-5}$, in agreement with the vanishing error of Theorem~\ref{thm:convex-deterministic}. In all selected runs, the exact consensus step required at most two inner iterations per round and never increased the total squared distance to the minimizer, i.e., $\sum_id^2(x_i^{t+1},x_\ast)\le\sum_id^2(y_i^{t+1},x_\ast)$ at every iteration, as predicted by~\eqref{eq:variance-ineq} with $z=x_\ast$. Finally, the median is robust to the faulty agents: for $n=20$ on the Erd\H{o}s-R\'enyi graph, the network mean of \texttt{Ours-Det} lies at distance $1.4\times10^{-3}$ from $x_\ast$, whereas the centralized Fr\'echet mean of the same data lies at distance $0.13$.

\subsection{Decentralized PCA on the Sphere}

We consider decentralized principal component analysis over the unit sphere $\mathbb{S}^{d-1} = \left\{ x\in\mathbb{R}^{d}:\|x\|=1 \right\},$ which has constant positive sectional curvature. Given observations
$\{z_k\}_{k=1}^{N}\subset\mathbb{R}^{d}$, we consider the nonconvex Rayleigh quotient problem
\begin{equation}
\label{eq:sphere_pca}
\min_{x\in\mathbb{S}^{d-1}}
F(x) = -\frac{1}{2N}\sum_{k=1}^{N}(z_k^\top x)^2 = -\frac{1}{2}x^\top Cx,
\end{equation}
where $C=\frac{1}{N}\sum_{k=1}^{N}z_kz_k^\top$.
The global minimizers of \eqref{eq:sphere_pca} correspond to the leading eigenvector of $C$. Optimization of eigenvalue problems under orthogonality constraints is a standard application of Riemannian optimization \cite{edelman1998geometry}. We generate $N=1000$ observations in dimension $d=20$. To introduce heterogeneity across agents, the dominant directions of the 100 base groups are separated from a common population direction by $0.9$ radians, with an additional perturbation of magnitude $0.25$ applied to each observation. All agents are initialized at the same point located $0.8$ radians from the population direction. We use the oracles \DGrad{} and \SGrad{} and select hyperparameters by the final squared gradient norm.

The third column of Fig.~\ref{fig:experiments} shows that the exact consensus step clearly improves network agreement over the one-step diffusion update, particularly on Erd\H{o}s-R\'enyi graphs and for larger $n$: for $n=50$ and $n=100$, the proposed methods reach a consensus variance of about $10^{-4}$, roughly one or more orders of magnitude below the diffusion methods. Cycle graphs converge more slowly for all methods, consistently with Section~\ref{sec:scaling}: the spectral gap of a cycle decays as $\Theta(1/n^2)$, whereas that of an Erd\H{o}s-R\'enyi graph with constant edge probability stays bounded away from zero.

The fourth column reports stationarity. On Erd\H{o}s-R\'enyi graphs, the proposed deterministic method attains the smallest squared gradient norm for all three network sizes, about $10^{-7}$ for $n=50$ and $n=100$, while the deterministic diffusion method remains above it at later iterations. The stochastic methods plateau higher because of gradient noise, but improve as $n$ grows. Overall, solving the consensus problem exactly substantially improves network agreement and, particularly with deterministic oracles, optimization accuracy on positively curved manifolds for both nonsmooth, geodesically convex objectives and smooth, non-geodesically convex objectives.

\section{Conclusion} \label{sec:Conclusion}
We developed a finite-time theory for the intrinsic Riemannian decentralized (stochastic) (sub)gradient descent on geodesically convex domains of manifolds with bounded sectional curvature, including positively curved ones. The exact weighted Fr\'echet-mean consensus step, whose first-order identity replaces Euclidean averaging throughout the analysis, contracts the Fr\'echet variance linearly, without an invariance assumption or a consensus step size, with a factor that is explicit in the curvature, the diameter, and the spectral gap and that is sharp in the flat limit. Building on this contraction, we obtained $\mathcal O(1/t)$ network disagreement and exact $\mathcal O(T^{-1/2})$ optimality-gap and stationarity guarantees, without logarithmic factors, for nonsmooth geodesically convex and smooth non-geodesically-convex objectives, with deterministic and stochastic oracles. In the flat limit, the deterministic and stochastic bounds recover the rate and network scaling of Euclidean decentralized gradient descent. Future work includes inexact inner Fr\'echet-mean solvers, removing the invariance requirement on the gradient half-step, sharper rates under strong geodesic convexity, and intrinsic gradient tracking.

\bibliographystyle{IEEEtran}
\bibliography{reference}

\appendix
\section*{Auxiliary Lemmas} \label{subsec:lemma}
We introduce the geometric properties and lemmas used in the analysis. First, recall that under the geometric conditions of Section~\ref{sec:prelim}, the WFM of points of $\mathcal X$ exists, is unique, and lies in $\mathcal X$ (Remark~\ref{rem:Frechet-mean-exist}). Thus, for $y_1^{t+1},\dots,y_n^{t+1}\in\mathcal X$, the point $x_i^{t+1}$ minimizes $\phi_i^t(x)=\frac{1}{2}\sum_{j=1}^n w_{ij}d^2(x,y_j^{t+1})$ over $\mathcal X$, whose Riemannian gradient is $-\sum_j w_{ij}\log_x(y_j^{t+1})$. Let $v:=\sum_jw_{ij}\log_{x_i^{t+1}}(y_j^{t+1})$. Since $\mathcal X$ is geodesically convex, the geodesic from $x_i^{t+1}$ to each $y_j^{t+1}$ stays in $\mathcal X$. By minimality, the derivative of $\phi_i^t$ at $x_i^{t+1}$ along this geodesic is nonnegative, i.e., $-\langle v,\log_{x_i^{t+1}}(y_j^{t+1})\rangle\ge0$. Multiplying by $w_{ij}$ and summing over $j$, we obtain $-\|v\|^2\ge0$, so $v=0$. Hence the consensus output satisfies
\begin{equation}\label{eq:wfm-foc}
\sum_{j=1}^n w_{ij}\log_{x_i^{t+1}}\big(y_j^{t+1}\big)=0,\qquad i=1,\dots,n.
\end{equation}

The next two relate geodesic distances to tangent-space quantities; they are the quantitative substitutes for the Euclidean law of cosines and for the isometry between a vector space and its tangent spaces, and they are where the constants $C_1$-$C_4$ enter.

\begin{lemma}[{\cite[Lemma 2]{wang2025distributed}}] \label{lemma:cosine-law}
Let $a,b,c \in \mathcal{X}$ and let Assumption~\ref{assum:manifold} hold. Then,
\begin{align*}
&C_1 d^2(b,c) +  d^2(a,b) - 2 \langle \log_b(a), \log_b(c) \rangle \geq d^2(a,c), \\
&C_2 d^2(b,c) +  d^2(a,b) - 2 \langle \log_b(a), \log_b(c) \rangle \leq d^2(a,c).
\end{align*}
\end{lemma}
\begin{lemma}[{\cite[Lemma 4]{sun2019escaping}}]\label{lemma:bound-diff-log}
Let $x, y, z \in \mathcal{X}$ with the distance between each pair of points not being greater than $D$. Then, under Assumption~\ref{assum:manifold} we have
\begin{align*}
    (1+C_3D^2)^{-1} d(y,z)  &\leq \lVert \log_{x}(y) - \log_{x}(z) \rVert  \\
    &\leq (1+C_4D^2)d(y,z).
\end{align*}
\end{lemma}

The next lemma states that the maps used by the algorithm are well-defined along its trajectory.
\begin{lemma}\label{lemma:stay-in-X}
Let Assumptions~\ref{assum:Network-topology} and \ref{assum:manifold} hold. Suppose that at iteration $t$ we have $x_i^t\in\mathcal{X}$ and
$y_i^{t+1}\in\mathcal{X}$ for all $i$. Consider Algorithm~\ref{alg:unified} with $\eta_t=\eta_0/\sqrt{t}$, where $\eta_0\le D/\delta$ under the deterministic oracles (\DSub, \DGrad) and $\eta_0\le D/G$ under the stochastic oracles (\SSub, \SGrad). Then the logarithmic and exponential maps appearing in
the algorithm are well-defined.
\end{lemma}

The next lemma is elementary. It sums one-iteration inequalities of the form $\eta_tb_t\le P_t-P_{t+1}+e_t$ with uniform weights, which avoids the factor $\log T$ produced by $\sum_{t\le T}\eta_t^2=\eta_0^2\sum_{t\le T}1/t$.
\begin{lemma}\label{lemma:bounded-potential}
Let $\eta_t=\eta_0/\sqrt t$ for $t\ge1$, and let $P_1,\dots,P_{T+1}$ satisfy $0\le P_t\le P_{\max}$ for every $t$. Then
\begin{align}
&\text{(i)}\quad\sum_{t=1}^T\frac{P_t-P_{t+1}}{\eta_t}\le\frac{P_{\max}\sqrt T}{\eta_0},\label{ineq:bounded-potential}\\
&\text{(ii)}\quad\sum_{t=1}^T\frac{1}{\sqrt t}\le2\sqrt T,\quad\text{and hence}\quad\sum_{t=1}^T\eta_t\le2\eta_0\sqrt T.\label{ineq:sum-sqrt}
\end{align}
\end{lemma}
\begin{proof}
(i) By summation by parts,
\begin{align*}
\sum_{t=1}^T\frac{P_t-P_{t+1}}{\eta_t}&=\frac{P_1}{\eta_1}+\sum_{t=2}^TP_t\Big(\frac1{\eta_t}-\frac1{\eta_{t-1}}\Big)-\frac{P_{T+1}}{\eta_T}\\
&\le P_{\max}\Big[\frac1{\eta_1}{+}\sum_{t=2}^T\Big(\frac1{\eta_t}{-}\frac1{\eta_{t-1}}\Big)\Big]=\frac{P_{\max}\sqrt T}{\eta_0},
\end{align*}
where the inequality uses $0\le P_t\le P_{\max}$ and that $1/\eta_t=\sqrt t/\eta_0$ is increasing, so every coefficient in the middle sum is nonnegative. (ii) Since $x\mapsto x^{-1/2}$ is decreasing, $\sum_{t=1}^Tt^{-1/2}\le1+\int_1^Tx^{-1/2}\,dx\le2\sqrt T$.
  
\end{proof}
Part (i) requires $P_t$ only to be nonnegative and uniformly bounded, not monotone.

The last two lemmas are the Riemannian substitutes for the spectral-gap inequality $\sum_{i,j}w_{ij}\|y_i-y_j\|^2\ge 2(1-\sigma_2(W))\sum_i\|y_i-\bar y\|^2$, which in Euclidean space follows from linear algebra on the stacked vector of iterates (challenge (C3) in Section~\ref{subsec:challenges}). Lemma~\ref{lemma:y_variance}, from our prior work, compares the Fr\'echet variance with the weighted pairwise disagreement. Lemma~\ref{lemma:local_global_consensus} is new and is the key step toward Theorem~\ref{prop:true-consensus-var_x_var_y_alg_1-no-assump}: it lower-bounds the \emph{local} disagreement between each agent's consensus output and its neighbors' points by the \emph{global} Fr\'echet variance of the network.

\begin{lemma}[{\cite[Lemma 6]{nguyen2026intrinsic}}] \label{lemma:y_variance}
Let Assumptions~\ref{assum:Network-topology} and \ref{assum:manifold} hold. At iteration $t$,
\begin{align*}
    & \mathrm{Var}(\{ y_i^t \}_{i=1}^n) \underset{\mathrm{(i)}}{\geq} \frac{1}{4n(1+C_3D^2)^2}\sum_{i=1}^n \sum_{j=1}^n w_{ij} d^2(y_i^t,y_j^t),  \\
    &\mathrm{Var}(\{ y_i^t \}_{i=1}^n) \underset{\mathrm{(ii)}}{\leq}  \frac{(1+C_4D^2)^2}{2n(1-\sigma_2(W))} \sum_{i=1}^n\sum_{j=1}^n w_{ij} d^2(y_i^t,y_j^t).
\end{align*}
\end{lemma}

\begin{lemma}\label{lemma:local_global_consensus}
Let Assumptions~\ref{assum:Network-topology} and \ref{assum:manifold} hold. At iteration $t$,
\begin{align*}
    \sum_{i,j} w_{ij} d^2(x_i^{t+1}{,} y_j^{t+1})  {\geq} \frac{n (1-\sigma_2(W)^2)}{(1+C_3D^2)^2 (1+C_4D^2)^2} \mathrm{Var}(\{ y_i^{t+1} \}).
\end{align*}
\end{lemma}

\begin{proof}
Fix $i$ and define $v_j:=\log_{x_i^{t+1}}(y_j^{t+1})\in T_{x_i^{t+1}}\mathcal M$, so that $\|v_j\|=d(x_i^{t+1},y_j^{t+1})$. By the first-order identity~\eqref{eq:wfm-foc}, $\sum_{j}w_{ij}v_j=0$.

We first establish an exact identity in $T_{x_i^{t+1}}\mathcal M$; this is the only place where the exactness of the consensus step enters. Expanding the squares and using $\sum_k w_{ik}=1$,
\begin{align*}
\sum_{j,k} w_{ij}w_{ik}\|v_j-v_k\|^2=2\sum_{j}w_{ij}\|v_j\|^2-2\Big\|\sum\nolimits_j w_{ij}v_j\Big\|^2.
\end{align*}
Since $\sum_j w_{ij}v_j=0$, this gives
\begin{align}\label{eq:app-tangent-identity}
\sum_{j}w_{ij}d^2(x_i^{t+1},y_j^{t+1})=\frac12\sum_{j,k}w_{ij}w_{ik}\,\|v_j-v_k\|^2.
\end{align}

Next, we return from tangent vectors to distances. By Lemma~\ref{lemma:bound-diff-log} with base point $x_i^{t+1}$, $\|v_j-v_k\|\ge(1+C_3D^2)^{-1}d(y_j^{t+1},y_k^{t+1})$. Substituting into \eqref{eq:app-tangent-identity} and summing over $i$,
\begin{align}\label{eq:app-two-hop}
\sum_{i,j}w_{ij}d^2(x_i^{t+1},y_j^{t+1})\ge\frac{1}{2(1+C_3D^2)^2}\,S,
\end{align}
where $S:=\sum_{i,j,k}w_{ij}w_{ik}\,d^2(y_j^{t+1},y_k^{t+1})$.

Finally, we recognize $S$ as a disagreement with respect to the two-hop matrix $W^2$. Since $W$ is symmetric, $\sum_i w_{ij}w_{ik}=(W^2)_{jk}$, so $S=\sum_{j,k}(W^2)_{jk}d^2(y_j^{t+1},y_k^{t+1})$. The matrix $W^2$ is symmetric, doubly stochastic, and entrywise nonnegative, and it has positive diagonal entries. Moreover, $(W^2)_{jk}\ge w_{jj}w_{jk}>0$ whenever $w_{jk}>0$, so the graph of $W^2$ contains that of $W$ and is connected. Hence $W^2$ satisfies Assumption~\ref{assum:Network-topology} for its own graph, and $\sigma_2(W^2)=\sigma_2(W)^2$ because $W$ is symmetric. Lemma~\ref{lemma:y_variance}(ii) applied to $W^2$ therefore gives
\begin{align*}
S\ge\frac{2n(1-\sigma_2(W)^2)}{(1+C_4D^2)^2}\,\mathrm{Var}(\{y_i^{t+1}\}).
\end{align*}
Substituting this bound into \eqref{eq:app-two-hop} proves the lemma.
  \end{proof}

\section*{Proofs of the Results in Section~\ref{sec:consensus}}

\begin{proof}[Proof of Theorem~\ref{prop:true-consensus-var_x_var_y_alg_1-no-assump}]
We first prove the curvature-weighted variance inequality~\eqref{eq:variance-ineq}. Fix $i$ and an anchor point $z\in\mathcal X$. Lemma~\ref{lemma:cosine-law} (lower bound) with $a=z$, $b=x_i^{t+1}$, and $c=y_j^{t+1}$ gives
\begin{align*}
d^2(y_j^{t+1},z)\ge{}& d^2(x_i^{t+1},z)+C_2d^2(x_i^{t+1},y_j^{t+1})\\
&-2\big\langle\log_{x_i^{t+1}}(y_j^{t+1}),\log_{x_i^{t+1}}(z)\big\rangle.
\end{align*}
Multiply by $w_{ij}$ and sum over $j$. Since $\sum_j w_{ij}=1$, the first term on the right becomes $d^2(x_i^{t+1},z)$; by~\eqref{eq:wfm-foc}, the cross term becomes $-2\langle\sum_jw_{ij}\log_{x_i^{t+1}}(y_j^{t+1}),\log_{x_i^{t+1}}(z)\rangle=0$. This yields~\eqref{eq:variance-ineq}.

Next, we pass to the global variance. Take $z=\bar y^{t+1}$ in~\eqref{eq:variance-ineq} and sum over $i$. Since $\sum_iw_{ij}=1$, the right-hand side becomes $\sum_jd^2(y_j^{t+1},\bar y^{t+1})=n\mathrm{Var}(\{y_i^{t+1}\})$, so
\begin{align}
n\mathrm{Var}(\{y_i^{t+1}\})&\ge\sum_i d^2(x_i^{t+1},\bar y^{t+1})+C_2Q\nonumber\\
&\ge n\mathrm{Var}(\{x_i^{t+1}\})+C_2Q,\label{ineq:variance-decrease}
\end{align}
where $Q:=\sum_{i,j}w_{ij}d^2(x_i^{t+1},y_j^{t+1})$ and the second inequality holds because $\bar x^{t+1}$ minimizes $\sum_i d^2(x_i^{t+1},\cdot)$ over $\mathcal X$ and $\bar y^{t+1}\in\mathcal X$.

Finally, we convert the local disagreement $Q$ into the global variance. By Lemma~\ref{lemma:local_global_consensus}, $C_2Q\ge n(1-\rho)\mathrm{Var}(\{y_i^{t+1}\})$, since $1-\rho=C_2(1-\sigma_2(W)^2)(1+C_3D^2)^{-2}(1+C_4D^2)^{-2}$. Substituting and dividing by $n$,
\begin{align*}
\mathrm{Var}(\{y_i^{t+1}\})\ge\mathrm{Var}(\{x_i^{t+1}\})+(1-\rho)\,\mathrm{Var}(\{y_i^{t+1}\}),
\end{align*}
which is $\mathrm{Var}(\{x_i^{t+1}\})\le\rho\,\mathrm{Var}(\{y_i^{t+1}\})$. Since $C_2\in(0,1]$, $\sigma_2(W)\in[0,1)$, and $C_3,C_4\ge0$, we have $\rho\in[0,1)$.
  \end{proof}

\hspace{-0.2cm}The proof of Theorem~\ref{thm:deterministic-consensus} uses the following elementary bound.
\begin{lemma}\label{lemma:bound-sum-sqrt_t}
Let $r\in(0,1)$ and $C_r := \frac{\sqrt{2}}{1-r} - \frac{2\sqrt{2}}{e \ln r}$. Then, for every $t\ge1$, $S_t := \sum_{k=0}^{t-1} \frac{r^k}{\sqrt{t-k}} \leq \frac{C_r}{\sqrt{t}}$.
\end{lemma}
\begin{proof}
Split the sum at $\lfloor t/2\rfloor$. For $k\le\lfloor t/2\rfloor$, we have $t-k\ge t/2$; for $k>\lfloor t/2\rfloor$, we have $r^k\le r^{t/2}$. Hence, with $j=t-k$ in the second part,
\begin{align*}
S_t &\le \frac{\sqrt{2}}{\sqrt{t}}\sum_{k=0}^{\infty} r^k + r^{t/2} \sum_{j=1}^{\lceil t/2 \rceil - 1} \frac{1}{\sqrt{j}}\\
&\le \frac{\sqrt{2}}{(1-r)\sqrt{t}} + r^{t/2} \int_{0}^{t/2} \frac{dx}{\sqrt{x}}
= \frac{\sqrt{2}}{(1-r)\sqrt t} + \frac{\sqrt{2}\, t\, r^{t/2}}{\sqrt{t}}.
\end{align*}
The function $\tau\mapsto\tau r^{\tau/2}$ is maximized at $\tau=-2/\ln r$, with maximum value $-2/(e\ln r)$; this bounds the last term and proves the claim.
  \end{proof}

\begin{proof}[Proof of Theorem~\ref{thm:deterministic-consensus}]
Under \DSub{} or \DGrad, $v_i^t=s_i(x_i^t)$ or $v_i^t=\mathrm{grad} f_i(x_i^t)$, and Assumption~\ref{assum:bounded-subgrad} or~\ref{assum:bounded-grad} bounds the length of the gradient step:
\begin{align}\label{ineq:bounded-gradient}
d(x_i^t,y_i^{t+1})=\|\log_{x_i^t}(y_i^{t+1})\|=\eta_t\|v_i^t\|\le\eta_t\delta.
\end{align}
Next, we derive a one-step recursion for the disagreement. Let $A_t:=\mathrm{Var}(\{x_i^t\})^{1/2}$; by the common initialization, $A_1=0$. Then
\begin{align*}
\sqrt n\,A_{t+1}&\overset{\text{(a)}}{\le}\Big(\rho\sum\nolimits_{i} d^2(y_i^{t+1}, \bar{y}^{t+1})\Big)^{1/2}\\
&\overset{\text{(b)}}{\le}\Big(\rho\sum\nolimits_{i} d^2(y_i^{t+1}, \bar{x}^{t})\Big)^{1/2}\\
&\overset{\text{(c)}}{\le}\sqrt\rho\Big(\sum\nolimits_{i} d^2(x_i^{t}, \bar{x}^{t})\Big)^{1/2}\\
&\quad+\sqrt\rho\Big(\sum\nolimits_{i} d^2(y_i^{t+1}, x_i^{t})\Big)^{1/2}\\
&\overset{\text{(d)}}{\le}\sqrt{n\rho}\,A_t+\sqrt{n\rho}\,\eta_t\delta,
\end{align*}
where (a) is Theorem~\ref{prop:true-consensus-var_x_var_y_alg_1-no-assump}; (b) holds because $\bar y^{t+1}$ minimizes $\sum_id^2(y_i^{t+1},\cdot)$ over $\mathcal X\ni\bar x^t$; (c) follows from the triangle inequality $d(y_i^{t+1},\bar x^t)\le d(x_i^t,\bar x^t)+d(y_i^{t+1},x_i^t)$ and Minkowski's inequality; and (d) uses~\eqref{ineq:bounded-gradient}. Hence $A_{t+1}\le\sqrt\rho\,(A_t+\eta_t\delta)$.

If $\rho=0$, then $A_{t+1}=0$. Otherwise, unrolling the recursion from $A_1=0$ and using $\eta_k=\eta_0/\sqrt k$,
\begin{align*}
A_{t+1}&\le\delta\sqrt{\rho}\sum_{k=1}^t(\sqrt{\rho})^{t-k}\eta_k=\delta\eta_0\sqrt{\rho}\sum_{k=0}^{t-1}\frac{(\sqrt{\rho})^{k}}{\sqrt{t-k}}\\
&\le\frac{\delta\eta_0\sqrt\rho\, C_{\sqrt\rho}}{\sqrt t},
\end{align*}
where the last inequality is Lemma~\ref{lemma:bound-sum-sqrt_t} with $r=\sqrt\rho$. Squaring gives the claim.
  \end{proof}

\begin{proof}[Proof of Theorem~\ref{thm:stochastic-consensus}]
The argument parallels the proof of Theorem~\ref{thm:deterministic-consensus}, now in mean square. Let $\hat g_i^t:=v_i^t$ be the stochastic direction ($\hat s_i^t$ under \SSub, $\widehat{\mathrm{grad}}f_i(x_i^t)$ under \SGrad), and let $g_i^t:=\mathbb E[\hat g_i^t\mid\mathcal F_t]$ ($s_i^t$ or $\mathrm{grad} f_i(x_i^t)$). Under either oracle, Assumptions~\ref{assum:bounded-subgrad}-\ref{assum:unbiased-estimator} give $\|g_i^t\|\le\delta$, $\mathbb E[\|\hat g_i^t-g_i^t\|^2\mid\mathcal F_t]\le\theta^2$, and $\|\hat g_i^t\|\le G$ a.s.

First, we bound the second moment of the gradient step. Since $\mathbb E[\hat g_i^t-g_i^t\mid\mathcal F_t]=0$, the cross term vanishes and
\begin{align*}
\mathbb E\|\hat g_i^t\|^2=\mathbb E\|g_i^t\|^2+\mathbb E\|\hat g_i^t-g_i^t\|^2\le\delta^2+\theta^2=M^2.
\end{align*}
Since $d(x_i^t,y_i^{t+1})=\eta_t\|\hat g_i^t\|$, it follows that
\begin{align}\label{ineq:stochastic-bounded-gradient}
\mathbb{E}[d^2(x_i^t,y_i^{t+1})]=\eta_t^2\,\mathbb E\|\hat g_i^t\|^2\le\eta_t^2M^2.
\end{align}

Next, we derive a recursion for $A_t:=(\mathbb{E}[\mathrm{Var}(\{x_i^t\})])^{1/2}$. By the common initialization, $A_1=0$. Since $\bar y^{t+1}$ minimizes $\sum_id^2(y_i^{t+1},\cdot)$ over $\mathcal X\ni\bar x^t$, we have
\begin{align*}
\mathbb E[\mathrm{Var}(\{y_i^{t+1}\})]\le\frac1n\sum\nolimits_i\mathbb E[d^2(y_i^{t+1},\bar x^t)].
\end{align*}
By the triangle inequality, $d(y_i^{t+1},\bar x^t)\le d(x_i^t,\bar x^t)+d(y_i^{t+1},x_i^t)$. We now apply Minkowski's inequality in the norm $\big(\frac1n\sum_i\mathbb E[(\cdot)^2]\big)^{1/2}$, i.e., jointly over the agents and the randomness. This gives
\begin{align}\label{ineq:stochastic-consensus-inequality}
\big(\mathbb E[\mathrm{Var}(\{y_i^{t+1}\})]\big)^{1/2}&\le A_t+\Big(\frac1n\sum_i\mathbb E[d^2(y_i^{t+1},x_i^t)]\Big)^{1/2}\nonumber\\
&\le A_t+\eta_tM,
\end{align}
where the second inequality is~\eqref{ineq:stochastic-bounded-gradient}. Moreover, taking expectations in Theorem~\ref{prop:true-consensus-var_x_var_y_alg_1-no-assump} yields $A_{t+1}^2\le\rho\,\mathbb E[\mathrm{Var}(\{y_i^{t+1}\})]$. Combining this with~\eqref{ineq:stochastic-consensus-inequality}, we obtain the recursion $A_{t+1}\le\sqrt\rho\,(A_t+\eta_tM)$.

Finally, we unroll this recursion. If $\rho=0$, then $A_{t+1}=0$ and the claim is immediate. Otherwise, since $A_1=0$ and $\eta_k=\eta_0/\sqrt k$,
\begin{align}\label{ineq:stochastic-At}
A_{t+1}\le M\eta_0\sqrt\rho\sum_{k=0}^{t-1}\frac{(\sqrt\rho)^k}{\sqrt{t-k}}\le\frac{\eta_0M\sqrt\rho\,C_{\sqrt\rho}}{\sqrt t},
\end{align}
where the last inequality is Lemma~\ref{lemma:bound-sum-sqrt_t} with $r=\sqrt\rho$. Squaring gives the claim.
  \end{proof}

\section*{Proofs of the Results in Section~\ref{sec:convex}}

Throughout this section, $f(\mathbf x^t)=\frac1n\sum_{i}f_i(x_i^t)$ denotes the lifted objective defined in the Introduction, and $x_\ast\in\mathcal X$ is a minimizer of~\eqref{prob:centralized-stochastic}.

\begin{proof}[Proof of Theorem~\ref{thm:convex-deterministic}]
Let $s_i^t:=s_i(x_i^t)\in\partial f_i(x_i^t)$ be the subgradient returned by \DSub, so that $y_i^{t+1}=\exp_{x_i^t}(-\eta_ts_i^t)$ and $\|s_i^t\|\le\delta$.

We first bound the progress of the subgradient half-step. Lemma~\ref{lemma:cosine-law} (upper bound) with $a=x_\ast$, $b=x_i^t$, and $c=y_i^{t+1}$ gives
\begin{align*}
d^2(y_i^{t+1},x_\ast)\le{}& C_1d^2(x_i^t,y_i^{t+1})+d^2(x_i^t,x_\ast)\\
&-2\big\langle\log_{x_i^t}(y_i^{t+1}),\log_{x_i^t}(x_\ast)\big\rangle.
\end{align*}
Here the comparison constant multiplying $d^2(x_i^t,y_i^{t+1})$ depends on $K_{\min}$ and on the length of the opposite side $d(x_i^t,x_\ast)\le D$, and is therefore at most $C_1$. Substituting $\log_{x_i^t}(y_i^{t+1})=-\eta_ts_i^t$ and rearranging,
\begin{align}\label{ineq:thm-convex-1}
-\eta_t\big\langle s_i^t,\log_{x_i^t}(x_\ast)\big\rangle\le{}&\frac12\big(d^2(x_i^t,x_\ast)-d^2(y_i^{t+1},x_\ast)\big)\nonumber\\
&+\frac{C_1}{2}\eta_t^2\|s_i^t\|^2.
\end{align}
By Definition~\ref{defn:subgradient} with $y=x_\ast$, $f_i(x_\ast)\ge f_i(x_i^t)+\langle s_i^t,\log_{x_i^t}(x_\ast)\rangle$, i.e., the left-hand side of~\eqref{ineq:thm-convex-1} is at least $\eta_t(f_i(x_i^t)-f_i(x_\ast))$. Using also $\|s_i^t\|\le\delta$ and averaging over~$i$,
\begin{align}\label{ineq:thm-convex-sum}
\eta_t\big(f(\mathbf x^t)-F(x_\ast)\big)\le{}&\frac{1}{2n}\sum_{i}\big(d^2(x_i^t,x_\ast)-d^2(y_i^{t+1},x_\ast)\big)\nonumber\\
&+\frac{C_1}{2}\eta_t^2\delta^2.
\end{align}

Next, we show that the exact consensus step is Fej\'er monotone, i.e., it does not increase the total squared distance to $x_\ast$. Taking $z=x_\ast$ in the variance inequality~\eqref{eq:variance-ineq} and dropping the nonnegative $C_2$-term,
$d^2(x_i^{t+1},x_\ast)\le\sum_jw_{ij}d^2(y_j^{t+1},x_\ast)$. Summing over $i$ and using $\sum_iw_{ij}=1$,
\begin{align}\label{ineq:fejer}
\sum_{i}d^2(x_i^{t+1},x_\ast)\le\sum_{i}d^2(y_i^{t+1},x_\ast).
\end{align}
We define the potential $P_t\triangleq\frac{1}{2n}\sum_id^2(x_i^t,x_\ast)$. Since the diameter of $\mathcal X$ is at most $D$, it satisfies $0\le P_t\le D^2/2$. Adding~\eqref{ineq:thm-convex-sum} and $\frac{1}{2n}$ times~\eqref{ineq:fejer}, we obtain the one-iteration bound
\begin{align}\label{ineq:convex-lifted}
\eta_t\big(f(\mathbf x^t)-F(x_\ast)\big)\le P_t-P_{t+1}+\frac{C_1}{2}\eta_t^2\delta^2.
\end{align}

It remains to pass from the local iterates to their Fr\'echet mean and to sum~\eqref{ineq:convex-lifted} without a logarithm. Since each $f_i$ is $\delta$-Lipschitz (Remark~\ref{rem:bounded-subgrad}) and by the Cauchy-Schwarz inequality,
\begin{align*}
F(\bar x^t)-F(x_\ast)&\le\frac{\delta}{n}\sum_id(\bar x^t,x_i^t)+f(\mathbf x^t)-F(x_\ast)\\
&\le\delta\,\mathrm{Var}(\{x_i^t\})^{1/2}+f(\mathbf x^t)-F(x_\ast).
\end{align*}
We now divide~\eqref{ineq:convex-lifted} by $\eta_t$ and substitute the result into the previous display. This gives
\begin{align*}
F(\bar x^t)-F(x_\ast)\le\frac{P_t-P_{t+1}}{\eta_t}+\frac{C_1\delta^2}{2}\eta_t+\delta\,\mathrm{Var}(\{x_i^t\})^{1/2}.
\end{align*}
Summing over $t=1,\dots,T$,
\begin{align}\label{ineq:convex-three-sums}
\sum_{t=1}^T\big(F(\bar x^t)-F(x_\ast)\big)\le{}&\sum_{t=1}^T\frac{P_t-P_{t+1}}{\eta_t}+\frac{C_1\delta^2}{2}\sum_{t=1}^T\eta_t\nonumber\\
&+\delta\sum_{t=1}^T\mathrm{Var}(\{x_i^t\})^{1/2}.
\end{align}
We bound the three sums separately. By Lemma~\ref{lemma:bounded-potential} with $P_{\max}=D^2/2$, the first sum is at most $D^2\sqrt T/(2\eta_0)$ and the second sum is at most $2\eta_0\sqrt T$. For the third sum, the common initialization gives $\mathrm{Var}(\{x_i^1\})=0$. For $t\ge2$, Theorem~\ref{thm:deterministic-consensus} gives $\mathrm{Var}(\{x_i^t\})^{1/2}\le\eta_0\delta\sqrt\rho\,C_{\sqrt\rho}/\sqrt{t-1}$. Hence, by Lemma~\ref{lemma:bounded-potential}(ii) with $T-1$ in place of $T$,
\begin{align*}
\sum_{t=1}^T\mathrm{Var}(\{x_i^t\})^{1/2}\le2\eta_0\delta\sqrt\rho\,C_{\sqrt\rho}\sqrt T.
\end{align*}
Substituting these bounds into~\eqref{ineq:convex-three-sums},
\begin{align*}
&\sum_{t=1}^T\big(F(\bar x^t)-F(x_\ast)\big)\le\frac{D^2\sqrt T}{2\eta_0}\\
&\qquad+\eta_0\delta^2\big(2\sqrt\rho\,C_{\sqrt\rho}+C_1\big)\sqrt T.
\end{align*}
Dividing by $T$ proves the theorem. The bound on $\min_{t\le T}F(\bar x^t)-F(x_\ast)$ follows since the minimum is at most the average.
  \end{proof}

\begin{proof}[Proof of Theorem~\ref{thm:convex-stochastic}]
Let $\hat s_i^t$ be the stochastic subgradient returned by \SSub{} and $s_i^t:=\mathbb E[\hat s_i^t\mid\mathcal F_t]\in\partial f_i(x_i^t)$ (Assumption~\ref{assum:unbiased-subgrad}). We follow the previous proof and indicate the changes.

For the subgradient half-step, we argue as in~\eqref{ineq:thm-convex-1}, now with $\log_{x_i^t}(y_i^{t+1})=-\eta_t\hat s_i^t$. Since $\log_{x_i^t}(x_\ast)$ is $\mathcal F_t$-measurable, $\mathbb E[\langle\hat s_i^t,\log_{x_i^t}(x_\ast)\rangle]=\mathbb E[\langle s_i^t,\log_{x_i^t}(x_\ast)\rangle]$. Taking expectations and using~\eqref{ineq:stochastic-bounded-gradient} for the term $\frac{C_1}{2}d^2(x_i^t,y_i^{t+1})$,
\begin{align}\label{ineq:convex-stoch-1}
-\eta_t\mathbb E\big\langle s_i^t,\log_{x_i^t}(x_\ast)\big\rangle\le{}&\frac12\big(\mathbb E[d^2(x_i^t,x_\ast)]-\mathbb E[d^2(y_i^{t+1},x_\ast)]\big)\nonumber\\
&+\frac{C_1}{2}\eta_t^2M^2.
\end{align}
Since $s_i^t\in\partial f_i(x_i^t)$ a.s., Definition~\ref{defn:subgradient} gives $-\eta_t\langle s_i^t,\log_{x_i^t}(x_\ast)\rangle\ge\eta_t(f_i(x_i^t)-f_i(x_\ast))$. Averaging~\eqref{ineq:convex-stoch-1} over $i$,
\begin{align*}
&\eta_t\mathbb E\big[f(\mathbf x^t)-F(x_\ast)\big]\le \frac{C_1}{2}\eta_t^2M^2\\
&\quad+\frac{1}{2n}\sum_i\big(\mathbb E[d^2(x_i^t,x_\ast)]-\mathbb E[d^2(y_i^{t+1},x_\ast)]\big).
\end{align*}
Inequality~\eqref{ineq:fejer} holds for every realization, since it only uses the consensus step. We define $P_t\triangleq\frac{1}{2n}\sum_i\mathbb E[d^2(x_i^t,x_\ast)]$, which again satisfies $0\le P_t\le D^2/2$. Taking expectations in~\eqref{ineq:fejer} and adding $\frac{1}{2n}$ times the result to the previous display, we obtain
\begin{align}\label{ineq:convex-stoch-lifted}
\eta_t\mathbb E\big[f(\mathbf x^t)-F(x_\ast)\big]\le P_t-P_{t+1}+\frac{C_1}{2}\eta_t^2M^2.
\end{align}

The Lipschitz bound of the previous proof holds for every realization. Let $A_t=(\mathbb E[\mathrm{Var}(\{x_i^t\})])^{1/2}$ be as in the proof of Theorem~\ref{thm:stochastic-consensus}. Taking expectations and using Jensen's inequality for the concave map $u\mapsto\sqrt u$,
\begin{align*}
\mathbb E\big[F(\bar x^t)-F(x_\ast)\big]\le\delta A_t+\mathbb E\big[f(\mathbf x^t)-F(x_\ast)\big].
\end{align*}
We now divide~\eqref{ineq:convex-stoch-lifted} by $\eta_t$ and substitute the result into the previous display. This gives
\begin{align*}
\mathbb E\big[F(\bar x^t)-F(x_\ast)\big]\le\frac{P_t-P_{t+1}}{\eta_t}+\frac{C_1M^2}{2}\eta_t+\delta A_t.
\end{align*}
Summing over $t=1,\dots,T$,
\begin{align}\label{ineq:convex-stoch-three-sums}
\sum_{t=1}^T\mathbb E\big[F(\bar x^t)-F(x_\ast)\big]\le{}&\sum_{t=1}^T\frac{P_t-P_{t+1}}{\eta_t}+\frac{C_1M^2}{2}\sum_{t=1}^T\eta_t\nonumber\\
&+\delta\sum_{t=1}^TA_t.
\end{align}
The first two sums are bounded as in the proof of Theorem~\ref{thm:convex-deterministic}. For the third sum, we have $A_1=0$, and~\eqref{ineq:stochastic-At} gives $A_t\le\eta_0M\sqrt\rho\,C_{\sqrt\rho}/\sqrt{t-1}$ for $t\ge2$. Hence, by Lemma~\ref{lemma:bounded-potential}(ii),
\begin{align}\label{ineq:sum-At}
\sum_{t=1}^TA_t\le2\eta_0M\sqrt\rho\,C_{\sqrt\rho}\sqrt T.
\end{align}
Substituting these bounds into~\eqref{ineq:convex-stoch-three-sums},
\begin{align*}
&\sum_{t=1}^T\mathbb E\big[F(\bar x^t)-F(x_\ast)\big]\le\frac{D^2\sqrt T}{2\eta_0}\\
&\qquad+\eta_0\big(2\delta M\sqrt\rho\,C_{\sqrt\rho}+C_1M^2\big)\sqrt T.
\end{align*}
Dividing by $T$ proves the theorem.
  \end{proof}

\section*{Proofs of the Results in Section~\ref{sec:nonconvex}}

Since parallel transport is linear and isometric, $F=\frac1n\sum_if_i$ is $L$-smooth whenever each $f_i$ is. For $x\in\mathcal X$, we write $\Gamma_x^{z}$ for parallel transport from $x$ to $z$ along the minimizing geodesic.

\begin{proof}[Proof of Theorems~\ref{thm:nonconvex-deterministic} and~\ref{thm:nonconvex-stochastic}]
We prove Theorem~\ref{thm:nonconvex-stochastic}. Theorem~\ref{thm:nonconvex-deterministic} is the special case $\hat g_i^t=g_i^t$ below, for which $\theta=0$ and $M=G=\delta$. Let $\hat g_i^t:=v_i^t$ and $g_i^t:=\mathrm{grad} f_i(x_i^t)$, and let $\mathbb E_t[\cdot]:=\mathbb E[\cdot\mid\mathcal F_t]$. As before, $A_t=(\mathbb E[\mathrm{Var}(\{x_i^t\})])^{1/2}$.

We first bound the effect of the gradient half-step on the objective. By the $L$-smoothness of $F$ (Definition~\ref{defn:smooth}) and $\log_{x_i^t}(y_i^{t+1})=-\eta_t\hat g_i^t$,
\begin{align*}
F(y_i^{t+1})\le F(x_i^t)-\eta_t\langle\mathrm{grad} F(x_i^t),\hat g_i^t\rangle+\frac{L}{2}\eta_t^2\|\hat g_i^t\|^2.
\end{align*}
Since $\mathrm{grad} F(x_i^t)$ is $\mathcal F_t$-measurable and $\mathbb E_t[\hat g_i^t]=g_i^t$, taking $\mathbb E_t$ gives
\begin{align}\label{ineq:nc-step1}
\mathbb E_t[F(y_i^{t+1})]\le{}& F(x_i^t)-\eta_t\langle\mathrm{grad} F(x_i^t),g_i^t\rangle\nonumber\\
&+\frac{L}{2}\eta_t^2\,\mathbb E_t\|\hat g_i^t\|^2.
\end{align}

The inner product in~\eqref{ineq:nc-step1} is taken at $x_i^t$, whereas stationarity is measured at $\bar x^t$. We therefore transport both gradients to $T_{\bar x^t}\mathcal M$. Let $\Gamma_i:=\Gamma_{x_i^t}^{\bar x^t}$. Since $\Gamma_i$ preserves inner products, adding and subtracting $\langle\mathrm{grad} F(\bar x^t),\Gamma_ig_i^t\rangle$ gives
\begin{align*}
&\langle\mathrm{grad} F(x_i^t),g_i^t\rangle-\langle\mathrm{grad} F(\bar x^t),\mathrm{grad} f_i(\bar x^t)\rangle\\
&\quad=\langle\Gamma_i\mathrm{grad} F(x_i^t)-\mathrm{grad} F(\bar x^t),\Gamma_ig_i^t\rangle\\
&\qquad+\langle\mathrm{grad} F(\bar x^t),\Gamma_ig_i^t-\mathrm{grad} f_i(\bar x^t)\rangle.
\end{align*}
By the $L$-smoothness of $F$ and $\|g_i^t\|\le\delta$, the first term on the right is at least $-L\delta\,d(x_i^t,\bar x^t)$. By the $L$-smoothness of $f_i$ and $\|\mathrm{grad} F(\bar x^t)\|\le\delta$, the same bound holds for the second term. Hence
\begin{align}\label{ineq:nc-transport}
\langle\mathrm{grad} F(x_i^t),g_i^t\rangle\ge{}&\langle\mathrm{grad} F(\bar x^t),\mathrm{grad} f_i(\bar x^t)\rangle\nonumber\\
&-2L\delta\,d(x_i^t,\bar x^t).
\end{align}

We now average~\eqref{ineq:nc-transport} over $i$. Since $\frac1n\sum_i\mathrm{grad} f_i(\bar x^t)=\mathrm{grad} F(\bar x^t)$, the first term on the right averages to $\|\mathrm{grad} F(\bar x^t)\|^2$. By the Cauchy-Schwarz inequality, $\frac1n\sum_id(x_i^t,\bar x^t)\le\mathrm{Var}(\{x_i^t\})^{1/2}$. Therefore,
\begin{align}\label{ineq:nc-average}
\frac1n\sum_i\langle\mathrm{grad} F(x_i^t),g_i^t\rangle\ge{}&\|\mathrm{grad} F(\bar x^t)\|^2 -2L\delta\,\mathrm{Var}(\{x_i^t\})^{1/2}.
\end{align}
We then average~\eqref{ineq:nc-step1} over $i$ and substitute~\eqref{ineq:nc-average}. After taking total expectations, Jensen's inequality gives $\mathbb E[\mathrm{Var}(\{x_i^t\})^{1/2}]\le A_t$, and~\eqref{ineq:stochastic-bounded-gradient} gives $\eta_t^2\,\mathbb E\|\hat g_i^t\|^2\le\eta_t^2M^2$. Hence
\begin{align}\label{ineq:F_y_F_x}
\frac1n\sum_{i}\mathbb E[F(y_i^{t+1})]\le{}&\frac1n\sum_{i}\mathbb E[F(x_i^t)]-\eta_t\mathbb E\|\mathrm{grad} F(\bar x^t)\|^2\nonumber\\
&+2L\delta\eta_tA_t+\frac L2\eta_t^2M^2.
\end{align}

Next, we show the key step: the exact consensus half-step does not increase a suitable network potential. Fix $i$ and $j$. Since $-F$ is also $L$-smooth, Definition~\ref{defn:smooth} applied to $-F$ gives
\begin{align*}
F(y_j^{t+1})\ge{}& F(x_i^{t+1})+\langle\mathrm{grad} F(x_i^{t+1}),\log_{x_i^{t+1}}(y_j^{t+1})\rangle\\
&-\frac L2d^2(x_i^{t+1},y_j^{t+1}).
\end{align*}
We multiply by $w_{ij}$ and sum over $j$. By~\eqref{eq:wfm-foc}, the inner products sum to zero. This is where the first-order identity~\eqref{eq:wfm-foc} replaces the averaged dynamics of Euclidean analyses. It follows that
\begin{align*}
F(x_i^{t+1})\le\sum_jw_{ij}\Big(F(y_j^{t+1})+\frac L2d^2(x_i^{t+1},y_j^{t+1})\Big).
\end{align*}
Averaging over $i$ and using $\sum_iw_{ij}=1$, we obtain the Riemannian smooth Jensen inequality
\begin{align}\label{ineq:F_x_F_y}
\frac1n\sum_{i}F(x_i^{t+1})\le\frac1n\sum_{i}F(y_i^{t+1})+\frac{L}{2n}Q,
\end{align}
where $Q=\sum_{i,j}w_{ij}d^2(x_i^{t+1},y_j^{t+1})$ is the consensus cost from the proof of Theorem~\ref{prop:true-consensus-var_x_var_y_alg_1-no-assump}.

The same cost $Q$ is controlled by the decrease of the variance. Indeed, dividing~\eqref{ineq:variance-decrease} by $n$ gives
\begin{align}\label{ineq:nc-cost}
\frac{C_2}{n}Q\le\mathrm{Var}(\{y_i^{t+1}\})-\mathrm{Var}(\{x_i^{t+1}\}).
\end{align}
This motivates the network potential
\begin{align*}
\Psi(\mathbf x):=\frac1n\sum_i\big(F(x_i)-F_{\inf}\big)+\frac{L}{2C_2}\mathrm{Var}(\{x_i\}).
\end{align*}
By~\eqref{ineq:F_x_F_y}, the first part of $\Psi$ increases by at most $\frac{L}{2n}Q$ across the consensus step. By~\eqref{ineq:nc-cost}, the second part decreases by at least the same amount. Hence
\begin{align}\label{ineq:nc-potential-decrease}
\Psi(\mathbf x^{t+1})\le\Psi(\mathbf y^{t+1}).
\end{align}

We now combine the two half-steps. Squaring~\eqref{ineq:stochastic-consensus-inequality} and using $A_t^2=\mathbb E[\mathrm{Var}(\{x_i^t\})]$, we have
\begin{align*}
\mathbb E[\mathrm{Var}(\{y_i^{t+1}\})]\le\mathbb E[\mathrm{Var}(\{x_i^t\})]+2M\eta_tA_t+M^2\eta_t^2.
\end{align*}
Let $P_t:=\mathbb E[\Psi(\mathbf x^t)]$. Adding $\frac{L}{2C_2}$ times the previous display to~\eqref{ineq:F_y_F_x} gives
\begin{align*}
\mathbb E[\Psi(\mathbf y^{t+1})]\le{}& P_t-\eta_t\mathbb E\|\mathrm{grad} F(\bar x^t)\|^2\\
&+L\Big(2\delta+\frac{M}{C_2}\Big)\eta_tA_t+\frac L2\Big(1+\frac1{C_2}\Big)M^2\eta_t^2.
\end{align*}
By~\eqref{ineq:nc-potential-decrease}, the left-hand side is at least $P_{t+1}$. Rearranging, we obtain the per-iteration descent inequality
\begin{align}\label{ineq:nonconvex-descent}
\eta_t\mathbb E\|\mathrm{grad} F(\bar x^t)\|^2\le{}& P_t-P_{t+1}+L\Big(2\delta+\frac{M}{C_2}\Big)\eta_tA_t\nonumber\\
&+\frac L2\Big(1+\frac1{C_2}\Big)M^2\eta_t^2.
\end{align}

Finally, we sum~\eqref{ineq:nonconvex-descent} without a logarithm. We first check that $P_t$ is uniformly bounded. Since $F$ is $\delta$-Lipschitz on the compact set $\mathcal X$, whose diameter is at most $D$, we have $0\le F(x)-F_{\inf}\le\delta D$ for every $x\in\mathcal X$. Moreover, $0\le\mathrm{Var}(\{x_i^t\})\le D^2$. Therefore, $0\le P_t\le P_{\max}:=\delta D+LD^2/(2C_2)$. Dividing~\eqref{ineq:nonconvex-descent} by $\eta_t$ and summing over $t=1,\dots,T$,
\begin{align}\label{ineq:nonconvex-three-sums}
\sum_{t=1}^T\mathbb E\|\mathrm{grad} F(\bar x^t)\|^2\le{}&\sum_{t=1}^T\,\frac{P_t{-}P_{t+1}}{\eta_t}+L\Big(2\delta{+}\frac{M}{C_2}\Big)\,\sum_{t=1}^T\,A_t\nonumber\\
&+\frac L2\Big(1+\frac1{C_2}\Big)M^2\sum_{t=1}^T\eta_t.
\end{align}
By Lemma~\ref{lemma:bounded-potential}, the first sum is at most $P_{\max}\sqrt T/\eta_0$ and the last sum is at most $2\eta_0\sqrt T$. The bound~\eqref{ineq:sum-At} on the middle sum also holds under \SGrad, since it only uses Theorem~\ref{thm:stochastic-consensus}. Substituting these bounds into~\eqref{ineq:nonconvex-three-sums},
\begin{align*}
&\sum_{t=1}^T\mathbb E\|\mathrm{grad} F(\bar x^t)\|^2\le\frac{P_{\max}\sqrt T}{\eta_0}\\
&\;+\eta_0LM\Big[2\Big(2\delta+\frac{M}{C_2}\Big)\sqrt\rho\,C_{\sqrt\rho}+\Big(1+\frac1{C_2}\Big)M\Big]\sqrt T.
\end{align*}
Dividing by $T$ proves Theorem~\ref{thm:nonconvex-stochastic}. Setting $M=\delta$ gives~\eqref{ineq:nonconvex-final-rate} and proves Theorem~\ref{thm:nonconvex-deterministic}. In both cases, the bound on the minimum follows since the minimum is at most the average.
\text{}  \end{proof}

\end{document}